\documentclass[12pt]{amsart}
\usepackage{textgreek}
\usepackage[english]{babel}
\usepackage{graphicx}
\usepackage{caption}
\usepackage{float}
\usepackage[normalem]{ulem}
\useunder{\uline}{\ul}{}
\usepackage{rotating}
\usepackage{gensymb}
\usepackage{tikz}
\usepackage{fancyhdr}
\usepackage{amssymb}
\usepackage{amsmath}
\usepackage{amsthm}
\usepackage{amsfonts}
\usepackage[all]{xy}
\usepackage{mathrsfs}
\usepackage{latexsym}
\usepackage{mathdots}
\usepackage{setspace}
\usepackage{hyperref}
\usepackage{booktabs}
\usepackage{longtable}
\usepackage{tabularx}
\usepackage{mathtools}
\usetikzlibrary{calc}
\hypersetup{
    colorlinks=true,
    linkcolor=blue,
    filecolor=blue,      
    urlcolor=blue,
    citecolor=red,
}
\usepackage{url}
\usepackage[utf8x]{inputenc}
\usepackage{graphicx}
\graphicspath{{images/}}
\usepackage[margin=1in]{geometry}
\usepackage{tikz-cd}
\usetikzlibrary{chains}
\usepackage{enumitem}
\usepackage{nicematrix}
\usepackage[title]{appendix}
\usetikzlibrary{positioning}
\tikzcdset{
  every arrow/.append style={
    shorten <=0pt,
    shorten >=0pt
  }
}
\tikzcdset{
  every label/.append style={font=\scriptsize\rmfamily}
}

\DeclareMathAlphabet{\mathcal}{OMS}{cmsy}{m}{n}
\DeclareFontFamilySubstitution{LGR}{\rmdefault}{cm}
\DeclareMathOperator{\Sym}{Sym}
\DeclareMathOperator{\ev}{ev}
\DeclareMathOperator{\Pic}{Pic}
\DeclareMathOperator{\Ch}{Ch}
\DeclareMathOperator{\Td}{Td}
\DeclareMathOperator{\Spec}{Spec}

\newtheorem{theorem}{Theorem}[section]
\newtheorem{lemma}[theorem]{Lemma}
\newtheorem{prop}[theorem]{Proposition}

\newtheorem{coro}[theorem]{Corollary}
\theoremstyle{definition}
\newtheorem{defn}[theorem]{Definition}

\newtheorem{example}[theorem]{Example}

\theoremstyle{remark}
\newtheorem{remark}[theorem]{Remark}
\newcommand{\bb}{\mathbb{P}}

\makeatletter
\let\thetitle\@title
\let\theauthor\@author
\makeatother
\begin{document}
\hyphenpenalty=5000
\tolerance=1000
\title{On the Chow ring of the moduli space $\mathcal{M}_{5,10}$}

\author{Yuhan Liu}
\address{Department of Mathematics, Brown University, Providence, RI, USA}
\email{yuhan\_liu2@brown.edu}
\begin{abstract}
In this paper, we prove that the rational Chow ring $A^*(\mathcal{M}_{5,10})$ is tautological.
\end{abstract}
\maketitle
\section{Introduction}

The moduli spaces $\mathcal{M}_{g,n}$ of smooth genus $g$ curves with $n$ distinct marked points provide a natural framework for studying intersection theory and enumerative geometry. One of the central problems is to understand their Chow rings $A^*(\mathcal{M}_{g,n})$.
Among all algebraic cycles, the tautological classes form a distinguished collection of natural classes, compatible with the forgetful and gluing operations on moduli spaces of stable curves. They generate the tautological ring $R^*(\mathcal{M}_{g,n})$, whose structure is very well-understood. This leads to the question of when the Chow ring is generated by tautological classes.

However, the Chow ring of $\mathcal{M}_{g,n}$ is far from being tautological in general.
Faro and Tamborini proved in \cite{FT} that the non-tautological algebraic cycles exists on $\mathcal{M}_{g,n}$ whenever $g \geq 2$ and $2g+n \geq 32$, or $2 \leq g \leq 12$ and $2g+n \geq 24$.
Consequently, for $g \geq 2$, the Chow ring can be tautological for only finitely many pairs $(g,n)$.
Determining  the Chow rings in the remaining cases is therefore a natural problem.

In \cite{GRR} \cite{M3} \cite{M4} \cite{M5} \cite{M6} \cite{M789}, the authors have proved that the rational Chow ring $A^*(\mathcal{M}_{g})$ is tautological for $2 \leq g \leq 9$. Canning and Larson proved $A^*(\mathcal{M}_{2,n})$ is tautological for $n \leq 10$; $A^*(\mathcal{M}_{3,n})$ is tautological for $n \leq 11$; $A^*(\mathcal{M}_{4,n})$ is tautological for $n \leq 11$; $A^*(\mathcal{M}_{5,n})$ is tautological for $n \leq 7$; $A^*(\mathcal{M}_{6,n})$ is tautological for $n \leq 5$ \cite{HS} \cite{HS2}. Furthermore, in \cite{Liu}, the author proved that $A^*(\mathcal{M}_{5,n})$ is tautological for $n=8$ and $n=9$. 
In \cite{Liu1}, the author established finite generation of $A^*(\mathcal{M}_{5,10})$. In this paper, we strengthen that finiteness result by proving all the generators are tautological:

\begin{theorem}\label{theorem}
    The Chow ring of $\mathcal{M}_{5,10}$ is tautological.
\end{theorem}

We follow the notation of \cite{Liu} and \cite{Liu1}. We recall the definitions for the reader's convenience.

\begin{defn}
Let $f: \mathcal{C}_{g,n} \rightarrow \mathcal{M}_{g,n}$ be the universal curve, which comes equipped with $n$ sections $\sigma_i: \mathcal{M}_{g,n} \rightarrow \mathcal{C}_{g,n}$, corresponding to the $i$-th marked point.
We define $\psi$ classes and $\kappa$ classes as $$\psi_i=\sigma_i^{*}c_1(\omega_f),$$ $$\kappa_i =f_*\left(c_1(\omega_f)^{(i+1)}\right).$$ We call these classes tautological classes of $\mathcal{M}_{g,n}$ and we call the subring $R^*(\mathcal{M}_{g,n})$ generated by these classes the tautological ring.
We also define $\lambda$ classes as $$\lambda_i=c_i\left(f_*\omega_f\right).$$
Note that by the Grothendieck-Riemann-Roch Theorem, we can prove that $\lambda$ classes can be expressed in terms of $\kappa$ classes. In particular, the $\lambda$ classes are tautological.
\end{defn}

\begin{defn}
    We say the Chow ring of $\mathcal{M}_{g,n}$ is tautological if $A^*(\mathcal{M}_{g,n})=R^*(\mathcal{M}_{g,n})$. That is, the Chow ring $A^*(\mathcal{M}_{g,n})$ is generated by tautological classes.
\end{defn}

\begin{defn}\label{M'}

Consider the following loci in $\mathcal{M}_{5,10} \setminus \mathcal{M}_{5,10}^3$. Let $\mathcal{M}_\omega$ denote the locus where nine of the marked points fail to impose independent conditions on quadrics in $\bb^4$. We further denote by $\mathcal{M}'$ the locus where any nine marked points impose independent conditions on quadrics, but all ten marked points fail to do so, and by $U_{10}$ the locus where all ten marked points impose independent conditions.

\end{defn}

As shown in \cite{Liu1}, the ten-tuples of marked points failing to impose independent conditions on quadrics, but where any nine do impose independent conditions, can be parametrized as follows:

\begin{defn}\label{M_E}
   
Let $\mathcal{M}_E$ denote the moduli space of tuples 
\[
(E,p_1,\ldots,p_{10},L),
\]
where:
\begin{enumerate}

\item
$E$ is a curve of arithmetic genus one, and $L$ is very ample, with the embedding $E\hookrightarrow \bb\bigl(H^0(E,L)^\vee\bigr)$ defined by its complete linear series having one of the configurations in Table~\ref{tab:configurations}.

\item
$p_1,\ldots,p_{10}$ are ordered, distinct points in the
smooth locus of $E$;

\item
$L^{\otimes2}\cong\mathcal O_E(p_1+ \cdots +p_{10}).$
\end{enumerate}  

Furthermore, we rigidify by scalar automorphisms of $L$, and the isomorphism in (3) is not part of the data.

\end{defn}

\begin{defn}\label{M''}
    Let $\mathcal{M}''$ be the moduli space parametrizing tuples $(C,p_1,\dots,p_{10},E)$, where $(C,p_1,\dots,p_{10})\in\mathcal M'$ and $E$ has one of the configurations in Table \ref{tab:configurations} and satisfies
\[
p_1,\ldots,p_{10}\in E_{\mathrm{sm}},
\qquad
\mathcal O_E(p_1+\cdots+p_{10})
\cong \mathcal O_E(2).
\]
\end{defn}
\textbf{Proof outline of the paper.}
In the papers by Samir Canning and Hannah Larson \cite{HS}\cite{HS2}, they proved that all classes in $\mathcal{M}_{5,n}$ supported on the hyperelliptic locus are tautological for $n \leq 16$, and all classes in $\mathcal{M}_{5,n}$ supported on the trigonal locus are tautological for $n \leq 12$. 
By excision, it suffices to show that the Chow ring of the open locus $\mathcal{M}_{5,10} \setminus \mathcal{M}_{5,10}^3$ in $\mathcal{M}_{5,10}$ is tautological, where $\mathcal{M}_{5,10}^k$ is the locus of curves of gonality $\leq k$. To do this, we consider the canonical models of such curves, which are complete intersections of three quadrics in $\bb^4$. The author's earlier proof that $\mathcal{M}_{5,10}$ has a finitely generated Chow ring proceeds by classifying those ten-tuples of marked points that fail to impose independent conditions on quadrics and writing down an explicit stratification of this space, whose fundamental classes give generators for $A^*(\mathcal{M}_{5,10})$. In the present paper, we show that all these classes are tautological, thereby completing the proof that $A^*(\mathcal{M}_{5,10})$ is tautological.

In Section 2, we prove all classes supported on the locus $\mathcal{M}_\omega$ are tautological. By excision, it suffices to prove the Chow ring $A^*((\mathcal{M}_{5,10} \setminus \mathcal{M}_{5,10}^3)\setminus \mathcal{M}_\omega)$ is tautological. Moreover, the Chow ring $A^*(U_{10})$ is tautological by Corollary 2.9 in \cite{Liu}. This further reduces the problem to proving that all classes supported on the locus $\mathcal{M}'$ are tautological. 
In Section 3, we find the generators of the Chow group of $\mathcal{M}_E$. Therefore, we know all the generators of $A^*(\mathcal{M}'')$. 
In Section 4, we prove the generators of $A^*(\mathcal{M}'')$ are (pullbacks of) tautological classes and the fundamental class $[\mathcal{M}']$ is tautological. Finally, we prove the main theorem of our paper.
The appendices list the 15 curve configurations and provide the Magma code used in the computation.

\textbf{Notation.} Throughout the paper, we use $A^*(\cdot)$ and $A_*(\cdot)$ to represent the Chow ring and the Chow group with $\textit{rational}$ coefficients respectively. We denote by $A_d(\cdot)$ the dimension-$d$ Chow group, equipped with its natural additive group structure. 

\textbf{Conventions.}\begin{enumerate}
    \item  For any vector bundle $\mathcal{K}$, we define its projectivization $\mathbb{P}\mathcal{K}:=\mathscr{P}\mathrm{roj}(\Sym^\bullet \mathcal{K}^\vee)$.
    \item  Unless otherwise specified, loci defined by conditions on geometric points, and their closures, are endowed with the reduced induced substack structure.
    \item  The ambient moduli space we are considering is $\mathcal{M}_{5,10} \setminus \mathcal{M}_{5,10}^3$.
    \item  In all excision sequences, unless otherwise specified, $A_*(X)$ denotes $\displaystyle\bigoplus_kA_k(X)$, with grading suppressed.
\end{enumerate}  

\textbf{Characteristic hypothesis.} We work over an algebraically closed field of characteristic 0.

\textbf{AI disclosure.} 
While preparing this manuscript, the author used GPT-6 Astra in
the following ways:
\begin{enumerate}
\item Implementing the Magma code in Appendix \ref{AB}.
\item Help reading, and understanding Mumford's paper \cite{GRR}, in particular for how Grothendieck-Riemann-Roch can be used to produce relations in Chow rings.
\item Typographical assistance, including help formatting tables, drawing TikZ figures, and deciding between several different ways of formatting notation (i.e., whether indices should be subscripts, superscripts, etc.).
\item Proofreading the final draft to catch typos.
\end{enumerate}

\textbf{Acknowledgments.} I would like to thank my PhD advisor Eric Larson for helpful guidance throughout this project and feedback on earlier drafts of this manuscript. I would also like to thank my co-advisor Brendan Hassett for comments on a draft of this manuscript.

\section{Classes supported on the locus $\mathcal{M}_\omega$}
By \cite[Proposition 2.1]{Liu}, $\mathcal{M}_\omega$ is the dependent locus where 8 of the marked points lie on a hyperplane. It is the disjoint union of $\{\mathcal{M}_{\omega,\{i,j\}}\}_{\{1 \leq i < j \leq 10\}}$, which is the locus where the points except $p_i$ and $p_j$ lie on a hyperplane. 

In this section, we prove that all classes supported on the locus $\mathcal{M}_\omega$ are tautological. It suffices to prove the fundamental class $[\mathcal{M}_{\omega,\{i,j\}}]$ and the Chow ring $A^*(\mathcal{M}_{\omega,\{i,j\}})$ are tautological.

\begin{prop}\label{prop2.1}
    For every $1 \leq i < j \leq 10$, the fundamental class $[\mathcal{M}_{\omega,\{i,j\}}]$ is tautological. 
\end{prop}
\textit{Proof}. By Proposition 3.1 in \cite{Liu}, we know that the locus where 8 points lie on a hyperplane in $\mathcal{M}_{5,8} \setminus \mathcal{M}_{5,8}^3$ is tautological.
Each $[\mathcal{M}_{\omega,\{i,j\}}]$ is the pullback of this locus under the forgetful map $\mathcal{M}_{5,10} \rightarrow \mathcal{M}_{5,8}$ forgetting the $i$-th and $j$-th points. 
Since pullbacks of tautological classes along forgetful maps are tautological, we know that $[\mathcal{M}_{\omega,\{i,j\}}]$ is tautological. \qed

\begin{prop}\label{prop2.2}
    For every $1 \leq i < j \leq 10$, the Chow ring of $\mathcal{M}_{\omega,\{i,j\}}$ is generated by tautological classes.
\end{prop}
\textit{Proof}. Without loss of generality, we prove the Chow ring of $\mathcal{M}_{\omega,\{9,10\}}$ is tautological. As in \cite{Liu1}, let $G$ be the subgroup of $PGL_5$ consisting of matrices of the form 
\[
\left(
\begin{array}{c|c|c}
1 & 0 & \begin{matrix}0&0&0\end{matrix} \\
\hline
0 & 1 & \begin{matrix}*&*&*\end{matrix} \\
\hline
0 & 0 & \\
0 & 0 & \mathrm{GL}_3 \\
0 & 0 &
\end{array}
\right).
\]
We denote the universal bundle over $BG$ by $\mathcal{W}'$, and let $\mathcal{W} \subset \mathcal{W}'$ be the subbundle associated to the space spanned by $(0,1,0,0,0),(0,0,1,0,0),(0,0,0,1,0),(0,0,0,0,1)$. Let $\mathcal{E}$ be the kernel of the evaluation map of all quadrics in $\bb^4$ at the marked points except the 8-th point; see \cite[Section 2]{Liu1}. Then we have the composition maps $$\mathcal{M}_{\omega,\{9,10\}} \subset G(3, \mathcal{E}) \rightarrow U' \subset (\mathbb{P}\mathcal{W})^7 \rightarrow \mathbb{P}\mathcal{W} \rightarrow BG,$$
where $U'$ denotes the open locus parametrizing seven-tuples of points that impose
independent conditions on quadrics in $\mathbb{P}^3$. 
By the projective and Grassmann bundle formulas, the Chow ring of $\mathcal{M}_{\omega,\{9,10\}}$ is generated by the Chern classes of the bundles arising from $BG$, the hyperplane classes corresponding to the marked points, and the Chern classes of the universal subbundle. Using the same method as in Section 3 of \cite{Liu}, we conclude that these classes are all tautological. Therefore, the Chow ring of $\mathcal{M}_{\omega,\{9,10\}}$ is tautological. \qed

By Propositions \ref{prop2.1} and \ref{prop2.2}, we have the following:

\begin{coro}\label{coro2.3}
    All classes supported on the locus $\mathcal{M}_{\omega}$ are tautological.
\end{coro}

\section{Chow group of $\mathcal{M}_E$}

Recall the locus $\mathcal{M}_E$ from Definition \ref{M_E}. 

\begin{prop}\label{smooth}
    The moduli space $\mathcal{M}_E$ is smooth of pure dimension 10.
\end{prop}
\textit{Proof.} We follow the definition of $m$-stability in \cite[Page 879]{S}. Every curve parametrized by $\mathcal{M}_E$ is 5-stable: Its singularities are nodes or elliptic $m$-fold points with $m \leq 5$, and its genus-one part is the whole curve, with level $10>5$. Moreover, each component of $E$ contains at least 2 markings, so there are no infinitesimal automorphisms.
We consider the moduli stack of $m$-stable curves $\overline{\mathcal{M}}_{1,10}(5)$. 
Take $\mathcal{C}(5)$ to be the universal curve. 
The square map $\Pic_{\mathcal{C}(5)/\overline{\mathcal{M}}_{1,10}(5)}^5 \rightarrow \Pic_{\mathcal{C}(5)/\overline{\mathcal{M}}_{1,10}(5)}^{10}$ is \'etale, and in particular smooth. 
Let $$\mathcal{R}=\overline{\mathcal{M}}_{1,10}(5) \times_{\Pic_{\mathcal{C}(5)/\overline{\mathcal{M}}_{1,10}(5)}^{10}} \Pic_{\mathcal{C}(5)/\overline{\mathcal{M}}_{1,10}(5)}^5.$$
By Corollary 2.2 in \cite{S2}, the moduli stack $\overline{\mathcal{M}}_{1,10}(5)$ is smooth, so $\mathcal{R}$ is smooth.
Since $\mathcal{M}_E$ is an open substack of $\mathcal{R}$, we conclude that $\mathcal{M}_E$ is smooth. 
Since $\overline{\mathcal{M}}_{1,10}(5)$ is irreducible and contains $\mathcal{M}_{1,10}$ as a dense open, it is pure of dimension 10.
Note that $\mathcal{R} \rightarrow \overline{\mathcal{M}}_{1,10}(5)$ is \'etale, so every irreducible component of $\mathcal{R}$ has dimension 10. 
Consequently, $\mathcal{M}_E$ is pure of dimension 10. \qed

\begin{prop}\label{prop3.1}

    The Chow group of the smooth locus $\mathcal{M}_E^\mathrm{sm}$ is trivial, i.e., $A_*(\mathcal{M}_E^\mathrm{sm})=\mathbb{Q}$.
\end{prop}

\textit{Proof}.
We use the identification $\mathcal{M}_E^\mathrm{sm} \subset \mathcal{C}_{1,9}$ constructed in the proof of Lemma 6.3 in \cite{Liu1}. Let $D_i=\sigma_i(\mathcal{M}_{1,9})$. Since \[
\mathcal C
_{1,9}\setminus\bigcup_{i=1}^{9}D_i
\cong\mathcal M_{1,10},
\]
and $A^*(\mathcal{M}_{1,9})=A^*(\mathcal{M}_{1,10})=\mathbb{Q}$ by \cite{B}, excision shows that $A^*(\mathcal{C}_{1,9})$ is generated by section classes $\big[D_1\big], \big[D_2\big], \dots, \big[D_9\big]$ and  the fundamental class $\big[\mathcal{C}_{1,9}\big]$.

\textit{Claim 1}. $\big[D_1\big], \big[D_2\big], \dots, \big[D_9\big]$ are linearly independent over $\mathbb{Q}$.

\textit{Proof}. Assume that there exist $a_1, \cdots, a_9$ such that $$\displaystyle\sum_{i=1}^9 a_i\big[\sigma_i(\mathcal{M}_{1,9})]=\displaystyle\sum_{i=1}^9 a_i\big[D_i\big]=0.$$
By clearing the denominators, we may assume $a_1, \dots, a_9 \in \mathbb{Z}$.
Restricting to a general fiber gives $\sum_{i=1}^9a_ip_i=0$, where $p_1, \dots, p_9$ are the corresponding marked points on $E$. 
Since the fiber is general and points satisfying this condition lie in a proper closed subset of $E^9$, we have $a_1=\cdots=a_9=0$. This finishes the proof of Claim 1.

Now we consider the excision sequence $$A_*(\mathcal{C}_{1,9} \setminus \mathcal{M}_E^\mathrm{sm}) \rightarrow A_*(\mathcal{C}_{1,9}) \rightarrow A_*(\mathcal{M}_E^\mathrm{sm}) \rightarrow 0.$$

\textit{Claim 2}. The image $\operatorname{Im}\left(A_*(\mathcal{C}_{1,9} \setminus \mathcal{M}_E^\mathrm{sm}) \rightarrow A_*(\mathcal{C}_{1,9})\right)$ is generated by $\big[D_1\big], \big[D_2\big], \dots, \big[D_9\big]$.

\textit{Proof}. Let $B_i \subset \mathcal{C}_{1,9}$ be the locus where $p_{10}=p_i$. Then $$\mathcal{C}_{1,9} \setminus \mathcal{M}_E^\mathrm{sm}=\bigcup_{i=1}^9B_i.$$
Moreover, a point of $B_i$ is a tuple $(E,p_1, \dots, p_9,q)$, where 
\begin{equation}\label{equation}
2q+2(p_1+p_2+p_3+p_4)-p_1-\cdots -p_9=p_i.   
\end{equation}

On a fixed pointed elliptic curve $E$, we have four such points satisfying the condition \eqref{equation}. We denote these points by $q_{\{1,i\}}, q_{\{2,i\}}, q_{\{3,i\}}$ and $q_{\{4,i\}}$. 

Therefore, we have $$q_{\{1,i\}}+q_{\{2,i\}}+q_{\{3,i\}}+q_{\{4,i\}}=2\left(p_i+\sum_{j=1}^9 p_j-2\sum_{j=1}^4p_j\right)$$  

The corresponding line bundles agree on each fiber, so they differ by a line bundle on $\mathcal{M}_{1,9}$. Since $A^1(\mathcal{M}_{1,9})=0$, their first Chern classes agree on $\mathcal{C}_{1,9}$.
As a consequence, in $A^1(\mathcal{C}_{1,9})$ we have $$\big[B_i\big]=2\big[D_i\big]+2\sum_{j=1}^9\big[D_j\big]-4\sum_{j=1}^4\big[D_j\big]$$

We write down the corresponding matrix under the map $A_*(\mathcal{C}_{1,9} \setminus \mathcal{M}_E^\mathrm{sm}) \rightarrow A_*(\mathcal{C}_{1,9})$:

\[\begin{pmatrix}
    0&-2&-2&-2&2&2&2&2&2\\
    -2&0&-2&-2&2&2&2&2&2\\
    -2&-2&0&-2&2&2&2&2&2\\
    -2&-2&-2&0&2&2&2&2&2\\
    -2&-2&-2&-2&4&2&2&2&2\\
    -2&-2&-2&-2&2&4&2&2&2\\
    -2&-2&-2&-2&2&2&4&2&2\\
    -2&-2&-2&-2&2&2&2&4&2\\
    -2&-2&-2&-2&2&2&2&2&4
\end{pmatrix}\]

A computation in \textsc{Magma} (see Appendix \ref{B1}) shows that this matrix has determinant $2^{10}=1024$, which implies that the span of the image of $\Big\{\big[B_i\big]\Big\}_{1 \leq i \leq 9}$ is the same as the span of $\Big\{\big[D_i\big]\Big\}_{1 \leq i \leq 9}$.
Therefore, we conclude that $A_*(\mathcal{M}_E^\mathrm{sm})=\mathbb{Q}$. \qed 

We use the stratification of $\mathcal{M}_E$ by configuration type and the distributions of ordered marked points, as in \cite[Section 6]{Liu1}, together with the smooth stratum $\mathcal{M}_E^\mathrm{sm}$. 
More precisely, for each configuration $k$ in Table \ref{tab:configurations}, let $C(k)$ be its set of irreducible components, and let $d_v$ be the degree of the component $v \subset \bb^4$. 
A valid marking distribution is a partition $\mathbb{I}=\left(I_v\right)_{v \in C(k)}$ of $\{1,2, \cdots, 10\}$ satisfying $|I_v|=2d_v$.
For $\alpha=(k,\mathbb{I})$, let $Z_\alpha$ be the locus parametrizing tuples $(E,p_1, \dots, p_{10},L)$ of configuration $k$, with $p_i$ lying on the component $v$ precisely when $i \in I_v$.
We equip each stratum $Z_\alpha$ with its reduced locally closed substack structure as we stated in the convention.

By the coordinate descriptions in the proof of \cite[Lemma 6.4]{Liu1}, a nodal $k$-cycle stratum has codimension $k$, and an elliptic $m$-fold stratum has codimension $m+1$.

\begin{coro}
    The Chow group of $\mathcal{M}_E$ is generated by $[\mathcal{M}_E]$ and $[Z_\alpha]$ for all possible $\alpha$.
\end{coro}

\textit{Proof}. By Proposition \ref{prop3.1} and \cite[Lemma 6.4]{Liu1}, the Chow group of each stratum is generated by its fundamental class. 
The statement then follows from excision. \qed

\begin{defn}
    Let $\alpha=(2,\{1,2, \dots,10\})$ (resp. $\alpha=(9,\{1,2, \dots,10\})$), which by our convention corresponds to the locus parametrizing tuples $(E,p_1, \dots, p_{10},L)$ where $E$ is an irreducible nodal (resp. cuspidal) curve. From now on, we denote the fundamental class of this locus by $[Z_\mathrm{node}]$ (resp. $[Z_\mathrm{cusp}$]). 
    
\end{defn}
We start by finding the relations of all these generators. After removing all trivial loci and adding all the relations, we have:

\begin{prop}\label{generators}
     The Chow group of $\mathcal{M}_E$ is generated by $[\mathcal{M}_E]$, $[Z_\mathrm{node}]$ and $[Z_\mathrm{node}]^2$.
\end{prop}

Let $\mathcal{M}_E^{\mathrm{ns}}$ be the complement of the smooth locus $\mathcal{M}_E^{\mathrm{sm}}$.
We first construct an oriented cover $\widetilde{\mathcal{M}_E^{\mathrm{ns}}}$ of $\mathcal{M}_E^{\mathrm{ns}}$, and a finite morphism $g:\widetilde{\mathcal{M}_E^{\mathrm{ns}}} \rightarrow \mathcal{M}_E^{\mathrm{ns}}$ parametrizing orientations of the dual graph over the nodal locus.
Forget the line bundle and all marked points except $p_1$. Furthermore, we contract all components not containing $p_1$ and obtain a forgetful map $$\mathcal{M}_E^{\mathrm{ns}} \rightarrow \big[V(4a^3+27b^2)/\mathbb{G}_m\big]=:\mathcal{X},$$where $a$ has weight 4 and $b$ has weight 6. 
Here $(a,b)$ represents the Weierstrass cubic $y^2=x^3+ax+b$, with the retained marked point at infinity.
Define $$\widetilde{\mathcal{X}}:=\big[\Spec k[a,b,c,r]/(c^2-3r,a+3r^2,b-2r^3)/\mathbb{G}_m\big],$$ where $(a,b,c,r)$ have weights $(4,6,1,2)$ respectively.
The morphism $\widetilde{\mathcal{X}} \rightarrow \mathcal{X}$ is finite and is \'etale of degree two over the nodal locus.
Set $$\mathcal{Y}:=\mathcal{M}_E^{\mathrm{ns}} \times_\mathcal{X} \widetilde{\mathcal{X}}, \qquad \widetilde{\mathcal{M}_E^{\mathrm{ns}}}=\mathcal{Y}_{\mathrm{red}},$$ and let $g$ be the induced projection.

We now explain the orientation encoded by this construction. 
The cubic has equation $y^2=(x-r)^2(x+2r)$.
When $r \neq 0$, its singular point $(r,0)$ is a node, with two distinct tangent lines $$y=c(x-r) \quad\text{and}\quad y=-c(x-r).$$
Thus a lift to $\widetilde{\mathcal{X}}$ specifies a square root of $3r$, thereby selecting one of the two branches at the node.
Under the contraction, the two branches at the node correspond to the two attaching points on the normalization of the component containing $p_1$.
Declare the point corresponding to the selected branch to be incoming, labeled 0, and the other to be outgoing, labeled $\infty$. 
This determines an orientation of the entire nodal cycle, which is recorded by the sign $\varepsilon$ below. Note that from our construction, replacing $c$ by $-c$ reverses this orientation.

We use the stratification of $\widetilde{\mathcal{M}_E^{\mathrm{ns}}}$ by configuration type, distributions of ordered marked points and an orientation (for the loci where the curve has at worst nodal singularities).

For the strata parametrizing tuples $(E,p_1, \dots, p_{10},L)$ where the singularities of $E$ are at worst nodal, we denote these strata by $\tilde{Z}_{\tilde{\alpha}}$, where $\tilde{\alpha}=(k,\mathbb{I},\varepsilon)$ where $\varepsilon \in \{+,-\}$. The first two entries of $\tilde{\alpha}$ use the same convention as in $\mathcal{M}_E$, while $\varepsilon$ records the orientation induced by the selected branch above.
For each nodal configuration, we fix a drawing of its dual graph as a cycle. 
Set $\varepsilon=+$ if the induced orientation is clockwise and $\varepsilon=-$ if it is counterclockwise.
On the normalization of each component, choose a coordinate with the incoming and outgoing attaching points at $0$ and $\infty$. Reversing the orientation interchanges these labels on every component.
Write $x_i$ as the coordinate of $p_i$.
Such coordinates are unique up to scaling.
Hence the function $$\frac{x_i}{x_j}$$ is well-defined whenever $p_i$ and $p_j$ lie on the same component.

For the strata parametrizing tuples $(E,p_1, \dots, p_{10},L)$ where the singularities of $E$ are elliptic $m$-fold points, the contracted cubic is cuspidal. Its reduced inverse image $\tilde{Z}_\alpha:=\big(g^{-1}(Z_\alpha)\big)_{\mathrm{red}}$ maps isomorphically to $Z_\alpha$. Therefore, we retain the index $\tilde{\alpha}=(k,\mathbb{I})=\alpha$ without an orientation sign.
Choose affine coordinates on the normalization components, with the singular point at $\infty$. Changes of these coordinates have the form $z_i \mapsto az_i+b_i$, with a common nonzero scalar $a$. 
Write $x_i$ as the coordinate of $p_i$.
We conclude that the rational function $$\frac{x_j-x_i}{x_r-x_s}$$ on the closure of each stratum is well-defined whenever $x_i, x_j$ lie on the same component and $x_r,x_s$ lie on the same component.

\begin{remark}

For a fixed marked curve, relabelling the components and its orientation may change both the marking partition and the orientation sign. When this occurs, we still view the resulting new index as another description of the same stratum. For example, we have $$\tilde{Z}_{\big(6,(\{1,2 \mid 3,4 \mid 5,6,7,8,9,10\}),+\big)}=\tilde{Z}_{\big(6,(\{3,4 \mid 1,2 \mid 5,6,7,8,9,10\}),-\big)}$$.
\end{remark}

\begin{example}
    Consider a two-cycle $E=C_\mathrm{top} \cup C_\mathrm{bottom}$, with intersection points $a$ on the left and $b$ on the right in the reference drawing. The two orientations are as follows:

\begin{table}[ht]
\centering
\begin{tabular}{c|c|c}
Orientation
& $(a,b)$ on $C_{\mathrm{top}}$
& $(a,b)$ on $C_{\mathrm{bottom}}$ \\
\hline
$+$ & $(0,\infty)$ & $(\infty,0)$ \\
$-$ & $(\infty,0)$ & $(0,\infty)$
\end{tabular}
\label{2-cycle orientation}
\end{table}
\end{example}

\begin{example}\label{example3.6}
    Consider a three-cycle $E=C_1\cup C_2 \cup C_3$, with intersection points $a, b$ and $c$ as shown in the following graph:

\begin{center}
\begin{tikzpicture}[scale=0.5]
    \coordinate (a) at (0,2);
    \coordinate (b) at (1.8,-1);
    \coordinate (c) at (-1.8,-1);

    \draw[thick] ($(a)!-0.12!(b)$) -- ($(a)!1.12!(b)$);
    \draw[thick] ($(b)!-0.12!(c)$) -- ($(b)!1.12!(c)$);
    \draw[thick] ($(c)!-0.12!(a)$) -- ($(c)!1.12!(a)$);

    \node[right=6pt] at ($(a)!0.5!(b)$) {$C_1$};
    \node[below=6pt] at ($(b)!0.5!(c)$) {$C_2$};
    \node[left=6pt]  at ($(c)!0.5!(a)$) {$C_3$};

    \fill (a) circle (3pt) node[above=3pt] {$a$};
    \fill (b) circle (3pt) node[below right=0.5pt] {$b$};
    \fill (c) circle (3pt) node[below left=2pt] {$c$};
\end{tikzpicture}
\label{3-cycle}
\end{center}

The two orientations are as follows:

\begin{center}
\begin{tabular}{c|c|c|c}
Orientation
& $(a,b)$ on $C_1$
& $(b,c)$ on $C_2$
& $(c,a)$ on $C_3$ \\ \hline
$+$ & $(0,\infty)$ & $(0,\infty)$ & $(0,\infty)$ \\
$-$ & $(\infty,0)$ & $(\infty,0)$ & $(\infty,0)$
\end{tabular}
\end{center}

\end{example}

\textit{Proof of Proposition \ref{generators}}.
We prove it by finding relations of the strata in the ambient space $\widetilde{\mathcal{M}_E^{\mathrm{ns}}}$ and then we take the pushforward of the relations in the ambient space $\mathcal{M}_E^{\mathrm{ns}}$ under $g$.

\textit{Claim.} Let $\alpha$ be obtained from $\tilde{\alpha}$ by forgetting the orientation. 
We have \[
g_*\big[\tilde{Z}_{\tilde{\alpha}}\big] = \begin{cases}
    2\big[Z_{\alpha}\big] & \text{if } E \text{ is irreducible and nodal, or is a nodal 2-cycle},  \\
    \big[Z_{\alpha}\big] & \text{otherwise}.
\end{cases}
\]

\textit{Proof}. For a nodal 2-cycle with components $C_\mathrm{top}$ and $C_\mathrm{bottom}$, reversing the orientation leaves the set of identifications \[0_{C_\mathrm{top}} \sim \infty_{C_\mathrm{bottom}}, \quad \infty_{C_\mathrm{top}} \sim 0_{C_\mathrm{bottom}}\] unchanged. Thus both orientation choices belong to the same indexed stratum in $\widetilde{\mathcal{M}_E^{\mathrm{ns}}}$. Thus the restriction of $g$ has degree 2.
Similarly, for an irreducible nodal curve, the two orientations belong to the same indexed stratum upstairs, so the restriction of $g$ has degree 2.

For a nodal cycle with at least three components, reversing the orientation reverses the cyclic gluing, resulting in a different indexed stratum. 
For example, we consider the 3-cycle in Example \ref{example3.6}. The clockwise orientation gives the set of identifications as \[\infty_{C_1} \sim 0_{C_2}, \quad \infty_{C_2} \sim 0_{C_3}, \quad \infty_{C_3} \sim 0_{C_1},\] while the counterclockwise orientation gives the set of identifications as  \[0_{C_1} \sim \infty_{C_2}, \quad 0_{C_2} \sim \infty_{C_3}, \quad 0_{C_3} \sim \infty_{C_1}.\]
Thus the two orientation choices over a general point of $Z_\alpha$ belong to two distinct indexed strata upstairs. Each restriction of $g$ therefore has degree 1.
This finishes the proof of the claim.

For the locus where the singularities of the curve $E$ are elliptic $m$-fold points, we have $$g_*\big[\tilde{Z}_\alpha\big]=\big[Z_\alpha\big],$$ since $g$ restricts to an isomorphism $\tilde{Z}_\alpha \cong Z_\alpha$.

\textnormal{(i)} Take $\tilde{\alpha}=\big(7,\{1,2,3,4\mid 9,10 \mid 7,8 \mid 5,6\},+\big)$. 
We define $A$ as the stratum where $\tilde{\alpha}=\big(8,\{2,4 \mid 1,3 \mid 9,10 \mid 7,8 \mid 5,6\},+\big)$, $B$ as the stratum where $\tilde{\alpha}=\big(8,\{2,3 \mid 1,4 \mid 9,10 \mid 7,8 \mid 5,6\},+\big)$, and $C$ as the stratum where $\tilde{\alpha}=\big(8,\{3,4 \mid 1,2 \mid 9,10 \mid 7,8 \mid 5,6\},+\big)$. Moreover, we define $D$ as the stratum where $\alpha=\big(14,\{1,2,3,4\mid 9,10 \mid 7,8 \mid 5,6\}\big).$
Denote their closures by $\overline{A},\overline{B},\overline{C},\overline{D}$ respectively.
Consider the rational function $$F_{12}:=\frac{x_1}{x_2}-1$$ on $\overline{\tilde{Z}_{\tilde{\alpha}}}$. 
Its zero divisor is $c\overline{D}$, where $c$ is a positive integer.
Its pole divisor is supported on $\overline{A}\cup \overline{B}$.
As this is our first divisor computation for the nodal stratum, we include the details. 
On the open stratum, the rational function $F_{12}$ is regular and nowhere zero.
So its divisor is supported on the boundary.
The codimension-one boundary consists of the elliptic 4-fold boundary $\overline{D}$ and the six orientated 5-cycle strata with incoming and outgoing pairs $$24|13, \quad 23|14, \quad 34|12, \quad 13|24, \quad 14|23, \quad 12|34.$$
Along $\overline{D}$, the attaching points collide while the markings remain distinct and are away from the singularities. Thus $F_{12}$ vanishes to positive order along $\overline{D}$.
At a five-cycle boundary, $F_{12}$ has a pole precisely when $p_1$ is outgoing and $p_2$ is incoming, namely along $A$ and $B$. 
Thus $F_{12}$ has a pole along $A$ and $B$ of some positive order.
Moreover, the transposition $(34)$ fixes the retained marking $p_1$, and therefore lifts to the oriented cover. It preserves $\frac{x_1}{x_2}-1$ and exchanges $\overline{A}$ and $\overline{B}$, so their pole multiplicities coincide. Denote the multiplicity by $b$.
That is $$\operatorname{div}\left(\frac{x_1}{x_2}-1\right)=c\overline{D}-b(\overline{A}+\overline{B}).$$

Consider the rational function $$\frac{x_7}{x_8}-1$$ on $\overline{\tilde{Z}_{\tilde{\alpha}}}$. Its pole divisor is empty, and its zero divisor is a multiple of $\overline{D}$. That is, $$\operatorname{div}\left(\frac{x_7}{x_8}-1\right)=a\overline{D}.$$ for some positive integer $a$. Therefore, we have $\overline{D} \sim 0$.

Write $$A_0=g_*[A], \quad B_0=g_*[B], \quad C_0=g_*[C], \qquad D_0=g_*[D].$$
Since $[D]=0$, pushing the above relations forward gives $$D_0=0, \qquad A_0+B_0=0.$$
Applying the permutations $(23)$ and $(24)$ to the latter relation on $\mathcal{M}_E^{\mathrm{ns}}$, we get $B_0+C_0=0$ and $A_0+C_0=0$ respectively. We conclude that $$A_0=B_0=C_0=0.$$

By symmetry, we know that the fundamental class of $\big[Z_{\alpha}\big]$ is 0 when the first entry $k$ of $\alpha$ is 8 or 14. 

\begin{remark}
Relabellings fixing $p_1$ can be lifted to the oriented cover.
If such a lift preserves the stratum and the rational function, it preserves the divisor multiplicities.
We use this fact without further mention of the explicit permutation.
After pushing forward along $g$, we use the permutation group $S_{10}$ on $\mathcal{M}_E^{\mathrm{ns}}$ to relabel the marked points, which yields the corresponding relations with the same coefficients. We refer to these arguments as ``by symmetry".

\end{remark}

\textnormal{(ii)} Take $\alpha=\big(14,\{1,2,3,4\mid 9,10 \mid 7,8 \mid 5,6\}\big)$. 
We define $A$ as the stratum where $\alpha=\big(15,\{2,4 \mid 1,3 \mid 9,10 \mid 7,8 \mid 5,6\}\big)$, $B$ as the stratum where $\alpha=\big(15,\{2,3 \mid 1,4 \mid 9,10 \mid 7,8 \mid 5,6\}\big)$, and $C$ as the stratum where $\alpha=\big(15,\{3,4 \mid 1,2 \mid 9,10 \mid 7,8 \mid 5,6\}\big)$. 

Consider the rational function $$G:=\frac{x_5-x_6}{x_1-x_2}$$ on $\overline{\tilde{Z}_{\alpha}}$. Its pole divisor is empty and its zero divisor is $a(\overline{A}+\overline{B})$. That is, $$\operatorname{div}\left(\frac{x_5-x_6}{x_1-x_2}\right)=a(\overline{A}+\overline{B}).$$
As this is our first divisor computation for the elliptic $m$-fold stratum, we include the details. 
Note that $G$ is a unit on the open stratum. So its zeros and poles lie on the boundary. 
The codimension-one boundary consists of the elliptic five-fold strata $A,B,C$, corresponding to the splittings $24|13$, $23|14$, $34|12$ respectively. 
Since $p_5$ and $p_6$ must remain in the same component and $p_1$ and $p_2$ are distinct points, the pole divisor of $G$ is empty.
Moreover, $G$ vanishes when exactly one of $p_1$ and $p_2$ goes to infinity, namely along $\overline{A}$ and $\overline{B}$.

Let $A_0=g_*[A], B_0=g_*[B], C_0=g_*[C]$.
Pushing the above relations forward gives $$A_0+B_0=0.$$
By symmetry, we get $B_0+C_0=0$ and $A_0+C_0=0$.
We conclude that $A_0+B_0=B_0+C_0=C_0+A_0=0$, which implies $$A_0=B_0=C_0=0.$$

By symmetry, we know that the fundamental class of $\big[Z_{\alpha}\big]$ is 0 when the first entry $k$ of $\alpha$ is 15.

\textnormal{(iii)} Take $\tilde{\alpha}=\big(3,\{1,2 \mid 3,4,5,6,7,8,9,10\},+\big)$. Consider the rational function $\frac{x_1}{x_2}-1$ on $\overline{\tilde{Z}_{\tilde{\alpha}}}$. We have $$\operatorname{div}\left(\frac{x_1}{x_2}-1\right)=a_3\overline{\tilde{Z}_{\big(10,\{1,2 \mid 3,4,5,6,7,8,9,10\}\big)}}.$$ for some positive integer $a_3$.
By symmetry, we conclude that the fundamental class of $\big[Z_{\alpha}\big]$ is 0 when the first entry $k$ of $\alpha$ is 10.

\textnormal{(iv)} Take $\tilde{\alpha}=\big(5,\{1,2,3,4 \mid 5,6,7,8 \mid9,10\},+\big)$. We have $$\operatorname{div}\left(\frac{x_9}{x_{10}}-1\right)=a_4\overline{\tilde{Z}_{\big(13,\{1,2,3,4 \mid 5,6,7,8 \mid 9,10\}\big)}}.$$ for some positive integer $a_4$.
By symmetry, we conclude that the fundamental class of $\big[Z_{\alpha}\big]$ is 0 when the first entry $k$ of $\alpha$ is 13.

We define $A$ as the stratum where $\tilde{\alpha}=(7,\{1,2,3,4 \mid 5,8 \mid 6,7 \mid 9,10\},+)$, $B$ as the stratum where $\tilde{\alpha}=(7,\{1,2,3,4 \mid 6,8 \mid 5,7 \mid 9,10\},+)$ and $C$ as the stratum where $\tilde{\alpha}=(7,\{1,2,3,4 \mid 5,6 \mid 7,8 \mid 9,10\},+)$.
Moreover, we have $$\operatorname{div}\left(\frac{x_7}{x_8}-1\right)=c\overline{\tilde{Z}_{\big(13,\{1,2,3,4 \mid 5,6,7,8 \mid 9,10\}\big)}}-b(\overline{A}+\overline{B}).$$ Thus we have $[A]+[B]=0$.
Let $A_0=g_*[A], B_0=g_*[B], C_0=g_*[C]$. The above arguments show $A_0+B_0=0$.
By symmetry, we have $A_0+C_0=B_0+C_0=0$. Therefore, $$A_0=B_0=C_0=0.$$
By symmetry, we conclude that the fundamental class of $\big[Z_{\alpha}\big]$ is 0 when the first entry $k$ of $\alpha$ is 7.

\textnormal{(v)} Take $\tilde{\alpha}=\big(6,\{1,2,3,4,5,6 \mid 7,8 \mid 9,10\},+\big)$. We have $$\operatorname{div}\left(\frac{x_7}{x_8}-1\right)=a_5\overline{\tilde{Z}_{\big(12,\{1,2,3,4,5,6 \mid 7,8 \mid 9,10\}\big)}}.$$ for some positive integer $a_5$.
By symmetry, we conclude that the fundamental class of $\big[Z_{\alpha}\big]$ is 0 when the first entry $k$ of $\alpha$ is 12.

\textnormal{(vi)} Take $\tilde{\alpha}=\big(4,\{1,2,3,4 \mid 5,6,7,8,9,10\},+\big)$. We define $A$ as the stratum where $\tilde{\alpha}=(6,\{2,4 \mid 1,3 \mid 5,6,7,8,9,10\},+)$, $B$ as the stratum where $\tilde{\alpha}=(6,\{2,3 \mid 1,4 \mid 5,6,7,8,9,10\},+)$, $C$ as the stratum where $\tilde{\alpha}=(6,\{3,4 \mid 1,2 \mid 5,6,7,8,9,10\},+)$.
We consider the rational function $\frac{x_1}{x_2}-1$ on $\overline{\tilde{Z}_{\tilde{\alpha}}}$, which gives $$\operatorname{div}\left(\frac{x_1}{x_2}-1\right)=b_6\overline{\tilde{Z}_{\big(11,\{1,2,3,4 \mid 5,6,7,8,9,10\}\big)}}-a_6(\overline{A}+\overline{B}),$$ where $a_6,b_6$ are positive integers.
Therefore, we have $$b_6\Big[\tilde{Z}_{\big(11,\{1,2,3,4 \mid 5,6,7,8,9,10\}\big)}\Big]=a_6\big([A]+[B]\big).$$
Let $A_0=g_*[A], B_0=g_*[B], C_0=g_*[C]$. 
The above argument shows that $$b_6\Big[Z_{\big(11,\{1,2,3,4 \mid 5,6,7,8,9,10\}\big)}\Big]=a_6\big(A_0+B_0\big).$$

By symmetry, we have $$b_6\Big[Z_{\big(11,\{1,2,3,4 \mid 5,6,7,8,9,10\}\big)}\Big]=a_6\big(B_0+C_0\big), \quad b_6\Big[Z_{\big(11,\{1,2,3,4 \mid 5,6,7,8,9,10\}\big)}\Big]=a_6\big(A_0+C_0\big).$$
Therefore, we conclude that

\[\begin{aligned}
\frac{b_6}{2a_6}\Big[Z_{\big(11,\{1,2,3,4 \mid 5,6,7,8,9,10\}\big)}\Big]
&=\Big[Z_{\big(6,\{2,4 \mid 1,3 \mid 5,6,7,8,9,10\}\big)}\Big] \\
&=\Big[Z_{\big(6,\{2,3 \mid 1,4 \mid 5,6,7,8,9,10\}\big)}\Big] \\
&=\Big[Z_{\big(6,\{3,4 \mid 1,2 \mid 5,6,7,8,9,10\}\big)}\Big].
\end{aligned}\]

Denote $\Big[Z_{\big(11,\{1,2,3,4 \mid 5,6,7,8,9,10\}\big)}\Big]$ by $E_{1234}$. 
Let $S$ be the set $\{5,6,7,8,9,10\}$.
Let $T_{ij}$ be the pushforward of the fundamental class of the stratum where $\tilde{\alpha}_{ij}=\big(5,\{1,2,3,4 \mid i,j \mid S\setminus\{i,j\}\},+\big)$ via $g$.
For $m,n \in S$, consider the rational functions $\frac{x_m}{x_n}-1$ on $\overline{\tilde{Z}_{\tilde{\alpha}}}$. We have $$c_6E_{1234}=d_6\displaystyle\sum_{k \in S\setminus \{m,n\}}\big(T_{mk}+T_{nk}\big).$$ for some positive integers $c_6, d_6$.
Note that $T_{mk},T_{nk}$ have the same coefficient because exchanging $m,n$ and simultaneously reversing the orientation preserves the rational function $\frac{x_m}{x_n}-1$ and exchanges the two families of boundary divisors after forgetting the orientation.

The coefficient matrix of these relations, with columns indexed by the 15 classes $T_{ij}$ and $E_{1234}$, is a $15 \times 16$ matrix. 
A computation in \textsc{Magma} (see Appendix \ref{B2}) shows that this matrix has rank 15.
Since the vector \[
\big(\underbrace{c_6, \dots, c_6}_{15},8d_6\big)^{\mathsf{T}}
\]
is in the kernel, it must generate the kernel.
Therefore, the above relations imply 
\begin{equation}\label{eq}
T_{ij}=\frac{c_6}{8d_6}E_{1234}.    
\end{equation}

By symmetry, the coefficients $c_6,d_6$ are independent of the chosen four-element subset.

Let $a,b,c,d \in \{1,2,3,4,5,6,7,8,9,10\}=:P$ and denote $\Big[Z_{\big(11,\{a,b,c,d \mid P\setminus\{a,b,c,d\}\}\big)}\Big]$ by $E_{abcd}$.
\textit{Claim}. $E_{abcd}$ does not depend on the choice of ${a,b,c,d} \in P$. That is, the strata of all the valid distributions of marked points of configuration $(11)$ have the same fundamental class.

\textit{Proof}. If $\{a,b,c,d\} \cap \{1,2,3,4\}=\varnothing$, then take $\{i,j\}=P \setminus \{a,b,c,d,1,2,3,4\}$. By the relation \eqref{eq}, we have $E_{abcd}=E_{1234}$. As a consequence, if $\{a,b,c,d\} \cap \{a',b',c',d'\}=\varnothing$, then $E_{abcd}=E_{a'b'c'd'}$.

If $\{a,b,c,d\} \cap \{a',b',c',d'\}$ has cardinality 3, without loss of generality we assume $a=a'$, $b=b'$ and $c=c'$. Then there exist $e,f,g,h \in P \setminus \{a,b,c,d,d'\}$. From the assertion above we have $E_{abcd}=E_{efgh}=E_{a'b'c'd'}$.

Since any two such tuples can be connected by a chain where adjacent tuples differ in one coordinate, we finish the proof of the claim. From now on, we denote the fundamental class corresponding to any of these strata by $E_{4,6}$. 

We also conclude that $T_{ij}$ are independent of the choice of $i$ and $j$. Thus the strata of all valid distributions of marked points of configuration $(5)$ have the same fundamental class. Moreover, the strata for all valid distributions of marked points of configuration $(6)$ have the same fundamental class which equals $\frac{b_6}{2a_6}E_{4,6}$.

\textnormal{(vii)} Take $\tilde{\alpha}=\big(3,\{1,2\mid 3,4,5,6,7,8,9,10\},+\big)$. We denote the fundamental classes of the strata in configurations $(5)$ and $(6)$ by $N_{2,4,4}$ and $N_{2,2,6}$. In \textnormal{(vi)}, we proved that 
\begin{equation}\label{NE}
N_{2,4,4} = \frac{c_6}{8d_6}E_{4,6} , \quad N_{2,2,6} = \frac{b_6}{2a_6}E_{4,6}.   
\end{equation}

We consider the rational function $\frac{x_3}{x_4}-1$ on $\overline{\tilde{Z}_{\tilde{\alpha}}}$, which gives 
\[\begin{aligned}
12e \cdot N_{2,2,6}+\binom{6}{3}f \cdot N_{2,4,4}-g'\Big[Z_{\big(10,\{1,2 \mid 3,4,5,6,7,8,9,10\}\big)}\Big]=
                                            12eN_{2,2,6}+20fN_{2,4,4}=0,    
\end{aligned}\]
where $e,f,g'$ are positive integers.
By the relation \eqref{NE}, we conclude that $$N_{2,2,6}=N_{2,4,4}=E_{4,6}=0,$$that is, all the strata coming from configurations $(5),(6)$ and $(11)$ have trivial fundamental classes.\\

Let $\mathcal{M}(4)$ denote the moduli stack of curves $(E,p_1,p_2,p_3,p_4)$, where $E$ is a reduced curve of arithmetic genus 1 that is either smooth, irreducible with one node or one cusp, or a cycle of two smooth rational components. $p_1,p_2,p_3,p_4$ are four distinct marked points contained in the smooth locus of $E$. Furthermore, we impose the stability condition that every irreducible component of $E$ must contain at least one of the marked points.

\begin{remark}
For simplicity of notation, we take the chosen four marked points to be $\{p_1,p_2,p_3,p_4\}$. By relabelling, the following constructions and statements apply to any choice of four of the ten marked points.
\end{remark}

Let $\mathcal{M} \subset \mathcal{M}_E$ be the locus parametrizing tuples $(E,p_1,\dots, p_{10},L)$ such that $E$ has configuration $(1),(2),(3),(4)$ or $(9)$. Forget the last six markings and the line bundle $L$, and contract any rational component containing none of the retained markings. Denote the resulting curve by $E^{\mathrm{st}}$. We obtain a forgetful morphism $$ \rho:\mathcal{M} \rightarrow \mathcal{M}(4), \qquad (E,p_1, \dots, p_{10},L) \longmapsto (E^{\mathrm{st}},p_1,p_2,p_3,p_4).$$ We will use this morphism to pull back relations from $\mathcal{M}(4)$ to $\mathcal{M}$.

\begin{remark}
    Note that the locus $\mathcal{M}_E \setminus \mathcal{M}$ has codimension at least 3 in $\mathcal{M}_E$.
    Let $d$ be the dimension of $\mathcal{M}_E$.
    In particular, $A_{d-2}(\mathcal{M}_E\setminus \mathcal{M})=0$. 
    The excision sequence gives $$A_{d-2}(\mathcal{M}_E\setminus \mathcal{M}) \rightarrow A_{d-2}(\mathcal{M}_E) \rightarrow A_{d-2}(\mathcal{M}) \rightarrow 0,$$ which implies that $A_{d-2}(\mathcal{M}_E)=A_{d-2}(\mathcal{M})$.
    Consequently, the relations obtained below between codimension-two cycle classes on $\mathcal{M}$ hold for the corresponding closure classes in $\mathcal{M}_E$.
\end{remark}

A point in $\mathcal{M}(4)$ is a tuple $(E,p_1, p_2,p_3,p_4)$, where $p_i \in E$. 
We take the embedding of $E$ given by the complete linear series $|p_1+p_2+p_3+p_4|$ into $\bb^3$.
Consider the evaluation map $H^0(\mathcal{O}_{\bb^3}(2)) \rightarrow H^0(\mathcal{O}_E(2))$, where $h^0(\mathcal{O}_{\bb^3}(2))=10$ and $h^0(\mathcal{O}_E(2))=8$. 
The kernel has dimension at least 2. 
We take two independent quadrics $Q_1$ and $Q_2$ in $\bb^3$.

\textit{Case 1}: $E$ is irreducible.  Note that $E$ is nondegenerate, which implies that the intersection $Q_1 \cap Q_2$ must be a complete intersection of degree 4.

\textit{Case 2}: $E$ is a union of two components. 
Assume that $Q_1$ and $Q_2$ have a common factor.
Then $Q_1=h\ell_1$ and $Q_2=h\ell_2$, where $\ell_1$ and $\ell_2$ are independent linear equations. 
As a consequence, 
$$E \subset V(h) \cup V(\ell_1,\ell_2),$$ which is a union of a line and a plane. 
Nondegeneracy of $E$ forces one component $E_1$ to be the line $V(\ell_1,\ell_2)$ and the other component $E_2$ to be contained in the plane $V(h)$.
In particular, $E_2$ is a smooth plane cubic. 
This contradicts the fact that $E_1$ and $E_2$ are both rational.
Therefore, in both cases, $Q_1 \cap Q_2$ is a complete intersection of degree 4.

Since $\deg E=4$, we conclude that $$E=Q_1 \cap Q_2.$$

Denote the coordinates of $\bb^3$ by $x,y,z,w$. 
For any subset $\{i,j,k\}$ of $\{1,2,3,4\}$, we have $h^0(\bb^3,\mathcal{I}_{p_i,p_j,p_k}(1))=1$. In particular, any three of the marked points cannot be collinear.
After a change in coordinates, we may assume $$p_1=[1:0:0:0], \quad p_2=[0:1:0:0],\quad p_3=[0:0:1:0], \quad p_4=[1:1:1:0].$$
Thus the conics in the plane $w=0$ passing through $p_1,p_2,p_3,p_4$ are spanned by $x(y-z),y(x-z)$.
Therefore, we may assume the equations of the two quadrics are $$Q_1: aw^2+bwx+cwy+dwz+x(y-z)=0, \quad Q_2: ew^2+fwx+gwy+hwz+y(x-z)=0.$$

Note that the stabilizer in $PGL_4$ of the four points is of the form 
\[\begin{bmatrix}
    1 & 0 & 0 & u \\
    0 & 1 & 0 & v \\
    0 & 0 & 1 & s \\
    0 & 0 & 0 & t
\end{bmatrix},\]
and we are going to use the stabilizer to eliminate some coefficients of the equations of $Q_1$ and $Q_2$.

Under the coordinate substitution $$x \mapsto x+uw, \qquad y \mapsto y+vw, \qquad z \mapsto z+sw,$$
the coefficients of $wy$ in $Q_1$, and of $wx,wy$ in $Q_2$ become $c+u, f+v, g+u-s$ respectively.
They vanish for the unique choice $$u=-c, \qquad v=-f, \qquad s=g-c.$$
Thus any such pair of quadrics admits a unique choice of translation to the form 
\begin{equation}\label{eqQ1Q2}
Q_1: Aw^2+(Bx+Cz)w+x(y-z)=0 \qquad Q_2: Dw^2+Fwz+y(x-z)=0.   
\end{equation}

Furthermore, the remaining coordinate change is $w \mapsto tw$ with $t \in \mathbb{G}_m$. 
Its action on the coefficients is:
$$t \cdot (A,B,C,D,F) = (t^2A,tB,tC,t^2D,tF).$$ 
As a consequence $\mathcal{M}(4) \subset \big[(\mathbb{A}^5\setminus0)/\mathbb{G}_m\big] \cong \bb(1,1,1,2,2)$.
By Proposition 2.10 in \cite{BD}, we have the isomorphism $\bb(1,1,1,2,2) \cong \overline{\mathcal{M}}_{1,4}(3)$.
By Lemma 4.1 in \cite{BD}, we know that $$A^*(\overline{\mathcal{M}}_{1,4}(3))=\mathbb{Q}[\lambda_{(3)}]/(\lambda_{(3)}^5),$$ where $\lambda_{(3)}$ is the first Chern class of the Hodge line bundle.

We introduce the following notation for classes in $A^*(\mathcal{M}(4))$.
For an unordered partition $I \mid J$ of $\{1,2,3,4\}$ into two nonempty subsets, let $A_{I \mid J}$ denote the fundamental class of the locus of 2-cycles whose components carry the markings indexed by $I$ and $J$ respectively. For example, $A_{1|234}$ corresponds to the distribution $p_1$ on one of the components and $p_2,p_3,p_4$ on the other component.
Let $C_{1234}$ and $N_{1234}$ denote the fundamental classes of the loci of irreducible curves with a cusp and a node respectively.

Denote the defining equations of $Q_1$ and $Q_2$ by $F_1$ and $F_2$ respectively, i.e., $V(F_i)=Q_i$ for $i=1,2$.

\textit{Case 1}. We compute $[A_{1|234}]$ in terms of $\lambda_{(3)}$. 
In this case, $Q_1 \cap Q_2$ is a union of a line $L'$ containing $p_1$ and a twisted cubic $C'$ containing $p_2,p_3$ and $p_4$.
The line $L'$ is not contained in the plane $w=0$, since $(Q_1 \cap Q_2) \bigcap \{w=0\}=\{p_1,p_2,p_3,p_4\}$.
Thus there is a point $p$ of $L'$ with its $w$-coordinate nonvanishing, say $p=[x_0:y_0:z_0:1]$.
The line $L'$ then has the form \begin{equation}\label{eqL}
y=sw,z=tw.
\end{equation}
By substituting \eqref{eqL} into \eqref{eqQ1Q2}, we get $$F_1\big|_{L'}: (A+tC)w^2+(B+s-t)xw ,\quad F_2\big|_{L'}:(D+tF-st)w^2+sxw.$$ 
Since they vanish for all $x$ and $w$, all the coefficients must vanish.
We conclude that $A+BC=0$ and $D+BF=0$, which are two equations with weighted degree 2.
Conversely, if $A+BC=0$ and $D+BF=0$, substitution shows that the line $L'=\{y=0,z=Bw\}$ is contained in $E=Q_1 \cap Q_2$.

Thus we conclude that $$[A_{1|234}]=4\lambda_{(3)}^2.$$

\textit{Case 2}. We compute $[A_{12|34}]$ in terms of $\lambda_{(3)}$. 
In this case, $Q_1 \cap Q_2$ is a union of two conics $C_1,C_2$ containing $p_1,p_2$ and $p_3, p_4$ respectively.
Since the plane $P_1$ spanned by $C_1$ is not the same as the plane $w=0$, it has the form $z=\lambda w$.
By plugging this form into equation \eqref{eqQ1Q2}, we get $$F_1|_{P_1}: (A+C\lambda)w^2+(B-\lambda)xw+xy,  \quad F_2|_{P_1}: (D+F\lambda)w^2-\lambda yw+xy.$$
Since they must be the same curve, we get $A-D=0$ and $B=0$, which are weighted degree 2 and weighted degree 1 equations respectively.
Conversely, if we have $A-D=0$ and $B=0$, then $Q_1 \cap Q_2 = V(F_1,F_2)=V(F_1,F_2-F_1)$, where $$F_1-F_2:z(w(C-F)+y-x)=0.$$ Thus the intersection $Q_1 \cap Q_2$ is indeed a union of two conics $C_1=V(F_1,z)$ and $C_2=V(F_2,w(C-F)+y-x)$.

Thus we conclude that $$[A_{12|34}]=2\lambda_{(3)}^2.$$

\textit{Case 3}. We compute $[C_{1234}]$ and $[N_{1234}]$ in terms of $\lambda_{(3)}$.
For $i=1,2$, let $M_i$ be the symmetric matrix such that $2F_i=X^{\mathsf{T}}M_iX$ where $X=(x,y,z,w)^\mathsf{T}$, and write $$G(u,v):=\det(uM_1+vM_2)=a_4u^4+4a_3u^3v+6a_2u^2v^2+4a_1uv^3+a_0v^4.$$

Define $$G_1:=a_0a_4-4a_1a_3+3a_2^2, \qquad G_2:=\det \begin{pmatrix}
    a_4 & a_3 & a_2\\
    a_3 & a_2 & a_1\\
    a_2 & a_1 & a_0
\end{pmatrix}.$$

By Example 2.24 in \cite{O}, a nonzero binary quartic has a root of multiplicity at least three if and only if $G_1=G_2=0$, and it has a root of multiplicity at least two if and only if $G_1^3-27G_2^2=0$.

In our case, a computation in \textsc{Magma} (see Appendix \ref{B3}) shows that the coefficients are 

\[
\begin{aligned}
    a_0 &= F^2, \qquad a_4=C^2,\\
    a_1 &= \frac{1}{2}F(B+C+F)+D,\\
    a_2 &= \frac{1}{6}\big((B+C+F)^2+2CF+4A+4D\big),\\
    a_3 &= \frac{1}{2}C(B+C+F)+A.
\end{aligned}
\]

In particular, $G_1$ has weighted degree 4 and $G_2$ has weighted degree 6.

By \cite[Example 3.1]{FMS}, the irreducible cuspidal and nodal loci correspond to the Segre symbols $[3,1]$ and $[2,1,1]$ respectively.
Together with the closure relations in \cite[Theorem 5.1]{FMS}, this identifies their closures in $\mathcal{M}(4)$ with the loci where $G$ has a root of multiplicity at least three and at least two respectively.

\textbf{The cuspidal locus.} Its closure is cut out by $$G_1=G_2=0.$$
A computation in \textsc{Magma} (see Appendix \ref{B4}) shows that the ideal $(G_1,G_2)$ is radical of height two. As a consequence, these equations define a reduced complete intersection of codimension 2.
Thus we conclude that $$[C_{1234}]=24\lambda_{(3)}^2.$$

\textbf{The nodal locus.} Its closure is cut out by $$G_1^3-27G_2^2=0.$$
A computation in \textsc{Magma} (see Appendix \ref{B5}) shows that the closed subscheme defined by this equation is reduced.
Thus we conclude that $$[N_{1234}]=12\lambda_{(3)}.$$

In summary, we have 
\begin{equation}\label{relations}
[A_{1|234}]=\frac{1}{6}[C_{1234}], \quad [A_{12|34}]=\frac{1}{12}[C_{1234}], \quad [N_{1234}]^2=6[C_{1234}].   
\end{equation}

Let $P=\{1,2,3,4,5,6,7,8,9,10\}$, and denote the fundamental class of the 2-cycle with marking partition $I|I^c$ by $D_{\{I\mid I^c\}}$. Define $$F_{\{i|jkl\}}:=\sum_{\substack{
I\subset P,\ |I|\in\{2,4,6,8\}\\
i\in I,\ \{j,k,l\}\subset I^c
}}
D_{I\mid I^c}, \qquad G_{\{ij|kl\}}:=\sum_{\substack{
I\subset P,\ |I|\in\{2,4,6,8\}\\
\{i,j\}\subset I,\ \{k,l\}\subset I^c
}}
D_{I\mid I^c}.$$
In other words, $F_{\{i|jkl\}}$ is the sum of the fundamental classes of all 2-cycle strata of partition types $(2,8)$ and $(4,6)$ for which $p_i$ lies on one component and $p_j,p_k,p_l$ lie on the other.
Similarly, $G_{\{ij|kl\}}$ is the sum of the fundamental classes of all 2-cycle strata of partition types $(2,8)$ and $(4,6)$ for which $p_i$ and $p_j$ lie on one component and $p_k,p_l$ lie on the other. The remaining six markings are distributed in all ways compatible with these types.

\begin{lemma}\label{reduced}
Let $U \subset \mathcal{M}$ be the open locus where every irreducible component contains at least one of the four retained marked points. The restriction of the forgetful map $\rho|_U$ is smooth.    
\end{lemma} 
\textit{Proof.} Let $B$ parametrize 10-pointed curves for which every irreducible component contains at least one of the four retained marked points, without the choice of $L$.
On $U$, no component is contracted, and the six forgotten marked points lie in the smooth locus of the curve. 
Thus the morphism $B \rightarrow \mathcal{M}(4)$ is smooth.

Let $\pi_B:\mathcal{C}_B \rightarrow B$ be the universal curve, with sections $\sigma_i':B \rightarrow \mathcal{C}_B$, and set $$D_B=\sum_{i=1}^{10}\sigma_i'(B).$$
Note that the morphism $$\Pic_{\mathcal{C}_B/B}^5 \longrightarrow \Pic_{\mathcal{C}_B/B}^{10}, \qquad [L] \rightarrow [L^{\otimes 2}].$$ is \'etale.
For simplicity, we denote $\Pic_{\mathcal{C}_B/B}^5$ and $\Pic_{\mathcal{C}_B/B}^{10}$ by $P^5$ and $P^{10}$ respectively.

The line bundle classes satisfying $L^{\otimes 2}\cong \mathcal{O}_E(p_1+\cdots +p_{10})$ are therefore parametrized by the \'etale base change $$R=B \times_{P^{10}}P^5,$$ where $B \rightarrow P^{10}$ is the section defined by $\big[\mathcal{O}_{\mathcal{C}_B}(D_B)\big]$.
The locus in $R$ where $L$ is very ample is open and identifies with $U$.
Thus $U \rightarrow B$ is \'etale, and its composition with the smooth morphism $B \rightarrow \mathcal{M}(4)$ is smooth. \qed

\begin{coro}
Taking the pullback of the above relations \eqref{relations} under $\rho$, we get 
\begin{equation}\label{eqM4}
F_{\{i|jkl\}}=\frac{1}{6}\big[Z_\mathrm{cusp}\big], \quad G_{\{ij|kl\}}=\frac{1}{12}\big[Z_\mathrm{cusp}\big], \quad \big[Z_\mathrm{node}\big]^2=6\big[Z_\mathrm{cusp}\big].    
\end{equation}    
\end{coro}
\textit{Proof.} The strata $Z_\mathrm{node}$, $Z_\mathrm{cusp}$ and all two-cycle strata appearing in $F_{\{i|jkl\}}$ and $G_{\{ij|kl\}}$ lie in $U$. By Lemma \ref{reduced}, the scheme-theoretic preimage is reduced at the generic points of the components contributing to these pullback cycles, so every such component occurs with multiplicity one. \qed

Let $M$ be the matrix of coefficients of the above relations. 
The corresponding matrix of the first two relations in equation \eqref{eqM4} has $$4\binom{10}{4}+3\binom{10}{4}=1470 \text{ rows }, \binom{10}{2}+\binom{10}{4}+1=256 \text{ columns }.$$
The columns are indexed first by the $(2,8)$ classes, represented by their two-element parts, then by the $(4,6)$ classes, represented by their four-element parts and finally by $\big[Z_\mathrm{cusp}\big]$. For each $i<j<k<l$, the seven corresponding rows are ordered as $$F_{\{i|jkl\}},F_{\{j|ikl\}},F_{\{k|ijl\}},F_{\{l|ijk\}},G_{\{ij|kl\}},G_{\{ik|jl\}},G_{\{il|jk\}}.$$

A computation in \textsc{Magma} (see Appendix \ref{B6}) shows that this matrix has rank 255.
Since the vector \[
\big(\underbrace{17, \dots, 17}_{45},\underbrace{1, \dots, 1}_{210},768\big)^{\mathsf{T}}
\]
is in the kernel, it must generate the kernel.

Therefore, we conclude that
\[
D_{I \mid I^c}=
\begin{cases}
    \displaystyle \frac{17}{768}\big[Z_{\mathrm{cusp}}\big], & |I|=2,\\[9pt]
    \displaystyle \frac{1}{768}\big[Z_{\mathrm{cusp}}\big], & |I|=4.
\end{cases}
\]

In particular, all the fundamental classes arising from configurations $(3),(4)$ and $(9)$ are rational multiples of $\big[Z_\mathrm{node}\big]^2$.
This finishes the proof of Proposition \ref{generators}. \qed

\section{Proof of Theorem \ref{theorem}}
Recall the loci $\mathcal{M}'$ and $\mathcal{M}''$ from Definitions \ref{M'} and \ref{M''}. 

Let $\pi:\mathcal{C}_E \rightarrow \mathcal{M}_E$ be the universal curve, with sections $\sigma_i':\mathcal{M}_E \rightarrow \mathcal{C}_E$ for $1 \leq i \leq 10$, and let $\mathcal{L}$ denote the universal line bundle. 
On the universal curve $\mathcal{C}_E$, we have $\mathcal{L}^{\otimes2}$ and $\mathcal{O}(\sigma_1'+\cdots +\sigma_{10}')$ isomorphic on fibers. 
We thus have $$\mathcal{L}^{\otimes2} = \mathcal{O}(\sigma_1'+\cdots +\sigma_{10}') \otimes \pi^*\mathcal{N}, $$
where $\mathcal{N}$ is a line bundle on $\mathcal{M}_E$.

Let $\mathcal{V}$ be the kernel of the evaluation map
\[
\ev: \Sym^2(\pi_*\mathcal L)\rightarrow\bigoplus_{i=1}^{10}\sigma_i'^*(\mathcal L^{\otimes2}).
\]

Let $\omega_\pi$ be the relative dualizing line bundle of $\pi$. 
Define $\lambda_E:=c_1(\pi_*\omega_\pi)$ and $\psi_i^E:=c_1(\sigma_i'^*\omega_\pi)$.
By the construction in Section 6 of \cite{Liu1}, we have the composition map $$q: \mathcal{M}''  \xhookrightarrow{\; j \;} G(3,\mathcal{V}) \rightarrow \mathcal{M}_E. $$
Recall that $p$ denotes the forgetful map $\mathcal{M}'' \rightarrow \mathcal{M}'$.
\begin{prop}\label{tauto}
    We have $q^*\lambda_E=20p^*\psi_i-4p^*\lambda_1$. In particular, $q^*\lambda_E$ is the pullback of a  tautological class via $p$.
\end{prop}

\begin{lemma}\label{lemma4.2}
    We have $\pi^*\pi_*\omega_\pi=\omega_\pi$. In particular, we have $\lambda_E=\psi_i^E$ and $\pi^*\lambda_E=c_1(\omega_\pi)$.
\end{lemma}
\textit{Proof}. By Lemma 3.3 in \cite{S}, $\omega_\pi$ is trivial on the fiber. Thus $\omega_\pi=\pi^*\mathcal{G}$ for some line bundle $\mathcal{G}$ on $\mathcal{M}_E$.
By the projection formula, we have 
\begin{align*}
\pi_*\omega_\pi = \pi_*\pi^*\mathcal{G} &= \pi_*(\pi^*\mathcal{G} \otimes \mathcal{O}_{\mathcal{C}_E}) \\
                                        &= \mathcal{G} \otimes \mathcal{O}_{\mathcal{M}_E}\\
                                        &= \mathcal{G}.
\end{align*}

Moreover, we have $\pi^*\pi_*\omega_\pi=\pi^*\mathcal{G}=\omega_\pi$.
Pulling back by $\sigma_i'$, we have $$\sigma_i'^*\pi^*\pi_*\omega_\pi=\pi_*\omega_\pi=\sigma_i'^*\omega_\pi.$$
Therefore, we get $\lambda_E=c_1(\pi_*\omega_\pi)=c_1(\sigma_i'^*\omega_\pi)=\psi_i^E$. Besides, $\pi^*\lambda_E=\pi^*c_1(\pi_*\omega_\pi)=c_1(\omega_\pi)$. \qed

Let $\mathcal{C}'$ be the universal curve over $\mathcal{M}'$, and let $\mathcal{C}''$ be the pullback along $p: \mathcal{M}'' \rightarrow \mathcal{M}'$.  
Therefore we have the following commutative diagram:
\[\begin{tikzcd}
    \mathcal{C}'' \arrow[r] \arrow[d,"f''"] &\mathcal{C}' \arrow[d,"f'"] \\
    \mathcal{M}'' \arrow[r,"p"] \arrow[d,"q"] &\mathcal{M}' \\
    \mathcal{M}_E
\end{tikzcd}\]

Moreover, we have the commutative diagram:

\[\begin{tikzcd}
    \mathcal{C}'' \arrow[r,hook, "i"] \arrow[d,"f''"] &\mathbb{P}((q^*\pi_*\mathcal{L})^\vee) \arrow[dl,"s"] \\
    \mathcal{M}''
\end{tikzcd}\]

On the universal curve $\mathcal{C}''$, we have line bundles $\omega_{f''}$ and $\mathcal{O}_{\mathcal{C}''}(1):=i^*\mathcal{O}_{\mathbb{P}((q^*\pi_*\mathcal{L})^\vee)}(1)$, which are the same on fibers. Therefore, they differ by a line bundle, that is, $$\omega_{f''}=\mathcal{O}_{\mathcal{C}''}(1) \otimes f''^*A.$$

\begin{lemma}\label{lemma4.3}
We have $p^*\lambda_1=q^*c_1(\pi_*\mathcal{L})+5c_1(A)$ and $p^*\psi_i=-\frac{1}{2}q^*\lambda_E+\frac{1}{2}q^*c_1(\mathcal{N})+c_1(A)$.
\end{lemma}

\textit{Proof.} By the push-pull formula, we have 
\begin{align*}
f''_*\omega_{f''} = f''_*\mathcal{O}_{\mathcal{C}''}(1) \otimes A &= f''_*i^*\mathcal{O}_{\mathbb{P}((q^*\pi_*\mathcal{L})^\vee)}(1) \otimes A \\
                                                                  &= s_*i_*i^*\mathcal{O}_{\mathbb{P}((q^*\pi_*\mathcal{L})^\vee)}(1) \otimes A\\
                                                                  &=q^*\pi_*\mathcal{L} \otimes A.
\end{align*}

We thus have $p^*\lambda_1=p^*c_1(f'_*\omega_{f'})=c_1(f''_*\omega_{f''})=c_1(q^*\pi_*\mathcal{L}) + 5c_1(A).$\\

We now prove the second equality.
We have \begin{align*}
    p^*\psi_i=p^*\sigma_i^*c_1(\omega_{f'}) &= \sigma_i^*c_1(\omega_{f''}) \\
                                            &= \sigma_i^*\left(c_1(\mathcal{O}_{\mathcal{C}''}(1))+c_1(f''^*A)\right)\\
                                            &= \sigma_i^* c_1(\mathcal{O}_{\mathcal{C}''}(1))+c_1(A) \\
                                            &=c_1(q^*\sigma_i'^*\mathcal{L})+c_1(A).
\end{align*}

By the conormal sequence for $\mathcal{M}_E \xhookrightarrow{\;\sigma_i'\;} \mathcal{C}_E \xrightarrow{\; \pi \;} \mathcal{M}_E$, we have $\sigma_i'^*\mathcal{O}(-\sigma_i')=\sigma_i'^*\omega_\pi$.
Therefore, we get
$$\sigma_i'^*\mathcal{O}(\sigma_1'+\cdots +\sigma_{10}') = \sigma_i'^*\mathcal{O}(\sigma_i')=(\sigma_i'^*\omega_\pi)^\vee.$$
Recall that $\mathcal{L}^{\otimes 2} = \mathcal{O}(\sigma_1'+\cdots +\sigma_{10}') \otimes \pi^*\mathcal{N}$. Therefore, we have
\begin{align*}
c_1(\sigma_i'^*\mathcal{L})=\frac{1}{2}c_1(\mathcal{N})+ \frac{1}{2}c_1(\sigma_i'^*\mathcal{O}(\sigma_1'+\cdots +\sigma_{10}')) &= \frac{1}{2}c_1(\mathcal{N})+\frac{1}{2}c_1((\sigma_i'^*\omega_\pi)^\vee) \\
                &= \frac{1}{2}c_1(\mathcal{N})-\frac{1}{2}\lambda_E.
\end{align*}

Finally, we conclude that $$p^*\psi_i=c_1(q^*\sigma_i'^*\mathcal{L})+c_1(A)=-\frac{1}{2}q^*\lambda_E+\frac{1}{2}q^*c_1(\mathcal{N})+c_1(A).$$ \qed

\textit{Proof of Proposition \ref{tauto}}. 
Let $\mathcal{M}_E^\mathrm{sn}$ be the open substack of $\mathcal{M}_E$ parametrizing tuples $(E,p_1, \dots, p_{10},L)$ where $E$ is at worst nodal.
By abuse of notation, we denote the universal map $\mathcal{C}_E^\mathrm{sn} \rightarrow \mathcal{M}_E^\mathrm{sn}$ by $\pi$.
Let $\mathcal{K}$ be a line bundle on $\mathcal{C}_E^\mathrm{sn}$. The Grothendieck-Riemann-Roch theorem in \cite{GRR} says $$\Ch(\pi_*\mathcal{K})-\Ch(R^1\pi_*\mathcal{K})=\pi_*\Big[\Ch(\mathcal{K}) \cdot (\Td(\omega_\pi^\vee)+\Theta_\Sigma)\Big],$$
where $\Sigma$ is the relative singular locus of $\pi$ and $\Theta_\Sigma:=(\Td^\vee \mathcal{O}_{\Sigma})^{-1}-1$.\\

$\left(\mathrm{I}\right)$ Take $\mathcal{K}$ to be $\mathcal{O}_{\mathcal{C}_E^\mathrm{sn}}$. Applying Grothendieck-Riemann-Roch, we have $$\Ch(\pi_*\mathcal{O}_{\mathcal{C}_E^\mathrm{sn}})-\Ch(R^1\pi_*\mathcal{O}_{\mathcal{C}_E^\mathrm{sn}})=\pi_*\Big[\Ch(\mathcal{O}_{\mathcal{C}_E^\mathrm{sn}}) \cdot (\Td(\omega_\pi^\vee)+\Theta_\Sigma)\Big].$$ 
Denote $c_1(\omega_\pi)$ by $K$. This is equivalent to saying

\begin{equation}\label{eq1}
\Ch(\mathcal{O}_{\mathcal{M}_E^\mathrm{sn}})-\Ch((\pi_*\omega_\pi)^\vee)=\pi_*\left(\frac{K}{e^K-1}\right)+\pi_*\Theta_\Sigma.       
\end{equation}

Moreover, we have $\pi_*(K^i)=0$ for any non-negative $i$. Indeed, by Lemma \ref{lemma4.2} we have $\pi^*\lambda_E=K$. Together with the push-pull formula we have $\pi_*\Big(\big[\mathcal{C}_E^\mathrm{sn}\big] \cdot K^i\Big)=\pi_*\Big(\big[\mathcal{C}_E^\mathrm{sn}\big] \cdot (\pi^*\lambda_E)^i\Big)=0$. 

We deduce from \eqref{eq1} that 
\begin{equation}
    \pi_*\Theta_\Sigma=1-\Ch((\pi_*\omega_\pi)^\vee)=1-e^{-\lambda_E}.
\end{equation}\\

$\left(\mathrm{II}\right)$ Take $\mathcal{K}$ to be the universal line bundle $\mathcal{L}$.
Grothendieck-Riemann-Roch gives 
\begin{equation}\label{eq3}
\Ch(\pi_*\mathcal{L})-\Ch(R^1\pi_*\mathcal{L})=\pi_*\left(e^{c_1(\mathcal{L})} \cdot \Td(\omega_\pi^\vee)\right)+\pi_*\left(e^{c_1(\mathcal{L})}\cdot \Theta_\Sigma\right).    
\end{equation}

Since $\mathcal{L}$ has positive degree on each irreducible component, $\Ch(R^1\pi_*\mathcal{L})=0$ by Grauert's theorem. Thus the left-hand side of \eqref{eq3} gives $\Ch(\pi_*\mathcal{L})$.

Let $D_i$ be the divisor in $\mathcal{C}_E^\mathrm{sn}$ corresponding to the section $\sigma_i'$ and $D:=D_1 + \cdots + D_{10}$. 
Let $\iota$ be the embedding $\Sigma \hookrightarrow \mathcal{C}_E^\mathrm{sn}$.

\textbf{Claim 1}. $e^D \cdot \Theta_\Sigma=\Theta_\Sigma.$

\textit{Proof of Claim 1}. The fact that the singular locus does not intersect the sections $\sigma_1', \dots, \sigma_{10}'$ implies that $\mathcal{O}(\sigma_1'+\cdots+\sigma_{10}')|_\Sigma=\mathcal{O}_\Sigma$. This shows $\iota^*D=0$. By Lemma 5.1 in \cite{GRR}, $\Theta_\Sigma=\iota_*\alpha$ for some class $\alpha$ on $\Sigma$. 

As a consequence, we conclude that \begin{align*}
    e^D \cdot \Theta_\Sigma = e^D \cdot \iota_* \alpha &= \iota_*(\iota^*e^D \cdot \alpha) \\
                                                       &= \iota_*(e^{\iota^*D}\cdot \alpha)\\
                                                       &= \iota_*\alpha=\Theta_\Sigma,
\end{align*}                            
which finishes the proof of Claim 1.
Now we simplify the right-hand side of \eqref{eq3}. Recall that $c_1(\mathcal{L})=\frac{1}{2}D+\frac{1}{2}\pi^*c_1(\mathcal{N})$.

We thus have 

\begin{align*}
\pi_*\left(e^{c_1(\mathcal{L})} \cdot \Td(\omega_\pi^\vee)\right)+\pi_*\left(e^{c_1(\mathcal{L})}\cdot \Theta_\Sigma\right) &= \pi_*\left(\pi^*e^{\frac{c_1(\mathcal{N})}{2}}\cdot e^{\frac{D}{2}} \cdot \Td(\omega_\pi^\vee)\right)+\pi_*\left(\pi^*e^{\frac{c_1(\mathcal{N})}{2}} \cdot \Theta_\Sigma\right) \\
                     &= e^{\frac{c_1(\mathcal{N})}{2}}\cdot \pi_*\left(e^{\frac{D}{2}} \cdot \Td(\omega_\pi^\vee)\right)+e^{\frac{c_1(\mathcal{N})}{2}} \cdot \pi_*\Theta_\Sigma\\
                     &=e^{\frac{c_1(\mathcal{N})}{2}} \cdot \pi_*\left(e^{\frac{D}{2}} \cdot \Td(\omega_\pi^\vee)+\Theta_\Sigma\right).
\end{align*}

\textbf{Claim 2}. $D_i^2=-K \cdot D_i$, $\pi_*D_i^2=-\lambda_E$ and $\pi_*D^2=-10\lambda_E$.
 
\textit{Proof of Claim 2}. By the push-pull formula, we get 
\begin{align*}
    D_i^2 = \sigma'_{i*}\left(\sigma_i^{\prime *}D_i \cdot \big[\mathcal{M}_E^\mathrm{sn}\big]\right) 
    &= \sigma'_{i*}\left(\sigma_i^{\prime *}D_i\right)=\sigma'_{i*}(-\lambda_E)\\
    &= \sigma'_{i*}\left(\sigma_i^{\prime *}\pi^*(-\lambda_E)\right)\\
    &=  \sigma'_{i*}\left(\sigma_i^{\prime *}(-K) \cdot \big[\mathcal{M}_E^\mathrm{sn}\big]\right)\\
    &= -K \cdot D_i.
\end{align*}

For the second equality, we use the first equality and get 
    $$\pi_*(D_i \cdot D_i) = \pi_*(-K \cdot D_i)=\pi_*\left(\pi^*(-\lambda_E) \cdot D_i\right)=-\lambda_E.$$
Since the sections are disjoint, we have $D_i \cdot D_j=0$ for $i \neq j$.
As a consequence, $\pi_*D^2=\displaystyle \sum_{i=1}^{10}\pi_*D_i^2=-10\lambda_E$.
This finishes the proof of Claim 2.

By Claim 2, we get 
\begin{align*}
\pi_*\left(e^{\frac{D}{2}} \cdot \Td(\omega_\pi^\vee)+\Theta_\Sigma\right) 
&= \pi_*\left(\frac{D}{2}-\frac{K}{2}\right) + \left(\pi_*\left(\frac{D^2}{8}-\frac{DK}{4}+\frac{K^2}{12}\right) +\lambda_E \right)+ \\ &\hspace{5cm}\text{terms of codimension} \geq 2 \\
&= 5 + \pi_*\left(\frac{3}{8}D^2\right)+\lambda_E+  \text{terms of codimension} \geq 2 \\
&= 5-\frac{11}{4} \lambda_E +  \text{terms of codimension} \geq 2.
\end{align*}

Working modulo classes of codimension at least two, we obtain
$$\Ch(\pi_*\mathcal{L}) \equiv \left(1+\frac{c_1(\mathcal{N})}{2}\right)\left(5-\frac{11}{4}\lambda_E\right).$$

In particular, we conclude that \begin{equation}\label{eq4}
c_1(\pi_*\mathcal{L})=-\frac{11}{4}\lambda_E+\frac{5}{2}c_1(\mathcal{N}).    
\end{equation}

\begin{remark}\label{rmk4.4}
Note that the classes in equation \eqref{eq4} are on $\mathcal{M}_E^\mathrm{sn}$, which are the pullbacks of the corresponding classes in $\mathcal{M}_E$. Furthermore, this equation holds over $\mathcal{M}_E$. Indeed, $\dim \mathcal{M}_E$ = 10 and $\dim \left(\mathcal{M}_E \setminus \mathcal{M}_E^\mathrm{sn}\right)=8$, which implies that $A_{9}\left(\mathcal{M}_E \setminus \mathcal{M}_E^\mathrm{sn}\right)=0.$ From the exact sequence $$A_9\left(\mathcal{M}_E \setminus \mathcal{M}_E^\mathrm{sn}\right) \rightarrow A_9(\mathcal{M}_E) \rightarrow A_9(\mathcal{M}_E^\mathrm{sn}) \rightarrow 0,$$
we deduce that $A_9(\mathcal{M}_E) \cong A_9(\mathcal{M}_E^\mathrm{sn})$. In particular, the relations stay the same.
\end{remark}

From Lemma \ref{lemma4.3}, we have $ p^*\lambda_1-q^*c_1(\pi_*\mathcal{L})=5c_1(A)=5p^*\psi_i+\frac{5}{2}q^*\lambda_E-\frac{5}{2}q^*c_1(\mathcal{N})$. 
In particular,
\begin{equation}\label{eq5}
 p^*\big(5\psi_i-\lambda_1\big)=q^*\left(-c_1(\pi_*\mathcal{L})+\frac{5}{2}c_1(\mathcal{N})-\frac{5}{2}\lambda_E\right).  
\end{equation}
Finally, we plug the relation \eqref{eq4} into \eqref{eq5} and multiply both sides by 4 to get 
\begin{equation}\label{eq6}
    p^*(20\psi_i-4\lambda_1)=4q^*\left(\frac{11}{4}\lambda_E-\frac{5}{2}c_1(\mathcal{N})+\frac{5}{2}c_1(\mathcal{N})-\frac{5}{2}\lambda_E\right)=q^*\lambda_E.
\end{equation} \qed

\begin{prop}\label{prop4.5}
    $q^*[Z_\mathrm{node}]$ is the pullback of a tautological class under $p$.
\end{prop}
\textit{Proof}. 
We first restrict to the locus $\mathcal{M}_E^\mathrm{sn}$. 
From \cite{GRR}, we have $\lambda_E=\frac{1}{12}(\kappa_1+\pi_*[\Sigma])$. As a consequence, we have \begin{align*}
    12 \lambda_E &= \pi_*\left(c_1(\omega_\pi)^2+[\Sigma]\right) \\
                 &= \pi_* K^2 + \pi_*[\Sigma] \\
                 &= \pi_*[\Sigma] = [Z_\mathrm{node}].
\end{align*} 
For the same reason as in Remark \ref{rmk4.4}, this relation extends to $\mathcal{M}_E$. Pulling back by $q$ gives $12q^*\lambda_E=q^*[Z_\mathrm{node}]$. The statement then follows from Proposition \ref{tauto}.
\qed

Recall that we have the composition map $q: \mathcal{M}''  \xhookrightarrow{\; j \;} G(3,\mathcal{V}) \rightarrow \mathcal{M}_E$. Let $\mathcal{S}$ be the universal subbundle corresponding to the Grassmann bundle $G(3,\mathcal{V})$. We thus have the following corollary:
\begin{coro}\label{coro4.6}
The Chow ring $A^*(\mathcal{M}'')$ is generated by  $q^*A^*(\mathcal{M}_E)$ and $j^*c_i(\mathcal{S})$ for $ 1 \leq i \leq 3$ via $j$.    
\end{coro}
\begin{remark}
    Since $\mathcal{M}''$ is an open substack of a Grassmann bundle over $\mathcal{M}_E$ and $\mathcal{M}_E$ is smooth, we conclude that $\mathcal{M}''$ is smooth. Thus it makes sense to talk about its Chow ring.
\end{remark}

\begin{prop}\label{prop4.7}
    The Chern classes $j^*c_i(\mathcal{S})$ for $ 1 \leq i \leq 3$ are tautological.
\end{prop}

\textit{Proof}. We have the following exact sequence: $$0 \rightarrow j^*\mathcal{S} \rightarrow \Sym^2(f_*^{''}\mathcal{O}_{\mathcal{C}''}(1)) \rightarrow f_*^{''}(\mathcal{O}_{\mathcal{C}''}(2)) \rightarrow 0.$$
Recall that $\mathcal{O}_{\mathcal{C}''}(1)=\omega_{f^{''}} \otimes f^{\prime\prime*}A^\vee$.
Thus $\Sym^2(f_*^{''}\mathcal{O}_{\mathcal{C}''}(1)) =\Sym^2(f_*^{''} \omega_{f^{''}} \otimes A^\vee)=\Sym^2(f_*^{''} \omega_{f^{''}}) \otimes (A^{\vee})^{\otimes 2}$ and $f_*^{''}(\mathcal{O}_{\mathcal{C}''}(2))=f_*^{''}((\omega_{f^{''}} \otimes f^{''*}A^\vee)^{\otimes2})=f_*^{''}(\omega_{f^{''}}^{\otimes 2}) \otimes (A^\vee)^{\otimes 2}$.
We rewrite the sequence and tensor it with $A^{\otimes 2}$: \begin{equation}
    0 \rightarrow j^*\mathcal{S} \otimes A^{\otimes 2} \rightarrow \Sym^2(f_*^{''} \omega_{f^{''}})  \rightarrow f_*^{''}\omega_{f^{''}}^{\otimes 2} \rightarrow 0.
\end{equation}

By Proposition \ref{generators}, $c_1(\mathcal{N})$ is a rational multiple of $\big[Z_\mathrm{node}\big]$. 
Together with Proposition \ref{tauto}, Lemma \ref{lemma4.3} and Proposition \ref{prop4.5}, we conclude that $c_1(A)$ is tautological.
By Whitney’s Formula, it suffices to prove all the Chern classes of $\Sym^2(f_*^{''} \omega_{f^{''}})$ and $f_*^{''}\omega_{f^{''}}^{\otimes 2}$ are tautological. 
The fact that all Chern classes of these two vector bundles are tautological follows from Example 5.16 in \cite{3264} and Grothendieck-Riemann-Roch respectively. \qed

\begin{lemma}\label{lemma4.9}
    The forgetful map $\mathcal{M}'' \rightarrow \mathcal{M}'$ has degree 1 over a non-empty open substack in $\mathcal{M}'$. 
\end{lemma}
\textit{Proof}. Let $\mathcal{M}''_\mathrm{sm}$ be the open locus of $\mathcal{M}''$ parametrizing tuples $(C,p_1, \dots,p_{10},E)$, where $E$ is smooth. 
Denote the complement of $\mathcal{M}''_\mathrm{sm}$ by $W$. 
We prove that $p$ has degree 1 over $\mathcal{M}'\setminus p(W)$, which we denote by $\mathcal{M}'_\mathrm{sm}$.
From our choice of $\mathcal{M}'_\mathrm{sm}$, the corresponding elliptic curve $E$ over a point in this locus must be smooth.

Assume that $E_1 \neq E_2$ are two (smooth) elliptic curves over the same point $(C,p_1,\dots,p_{10})$ of $\mathcal{M}'_\mathrm{sm}$. 
Denote $H^0(\bb^4,\mathcal{I}_{E_1}(2))$ and $H^0(\bb^4,\mathcal{I}_{E_2}(2))$ by $V_1$ and $V_2$ respectively.
Both $V_1$ and $V_2$ have dimension 5.
Let $V$ be the intersection of the vector spaces $V_1$ and $V_2$.

The intersection of two linearly independent quadrics $Q_1, Q_2 \in V$ is a surface of degree 4. Indeed, the fact that $E_1$ and $E_2$ are nondegenerate implies that these two quadrics cannot have common irreducible components. Thus $Q_1 \cap Q_2$ is a complete intersection.

\textit{Case 1}: The intersection $Q_1 \cap Q_2$ is irreducible. Then we pick another quadric $Q_3 \in V$ such that $Q_1$, $Q_2$ and $Q_3$ are linearly independent. We have $$E_1 \cup E_2 \subset Q_1 \cap Q_2 \cap Q_3,$$ where $E_1 \cup E_2$ is a curve of degree 10 and the complete intersection $Q_1 \cap Q_2 \cap Q_3$ is a curve of degree 8. This is impossible by comparing degrees.

\textit{Case 2}: The intersection $Q_1 \cap Q_2$ is a union of two irreducible surfaces of degree 3 and degree 1. Denote the surface of degree 3 by $S$. 
It is a possibly singular cubic scroll in $\bb^4$, whose ideal sheaf is generated by 3 quadrics.
Since $\dim V \geq 4$, there exists a quadric $Q_3 \in V$, such that $Q_3 \in V \setminus H^0(\bb^4, \mathcal{I}_S(2))$.
Thus we have $$E_1 \cup E_2 \subset S \cap Q_3,$$ where $E_1 \cup E_2$ is a curve of degree 10 and $S \cap Q_3$ is a curve of degree 6. This is impossible by comparing degrees.
Note that an irreducible degree 2 surface in $\bb^4$ is degenerate, so we have already listed all possible cases. 

Since $p$ is proper, $p(W)$ is closed in $\mathcal{M}'$. The same argument shows that the restriction of $p$ to $\mathcal{M}''_\mathrm{sm}$ has zero-dimensional fibers. Since $\dim \mathcal{M}''_\mathrm{sm}=\dim \mathcal{M}_E+\dim G(3,6)=19$, its image has dimension 19. In particular, $\dim \mathcal{M}' \geq 19$. Since $p(W)$ is closed and has dimension at most 18, the open subset $\mathcal{M}' \setminus p(W)$ is nonempty. \qed

\begin{coro}\label{coro4.8}
    The Chow ring $A^*(\mathcal{M}'')$ is generated by pullbacks of tautological classes via the forgetful map $p$. In particular, the Chow group of $\mathcal{M}'$ is generated by tautological classes.
\end{coro}
\textit{Proof}. The first statement follows from Proposition \ref{generators}, Corollary \ref{coro4.6}, Proposition \ref{prop4.5} and Proposition \ref{prop4.7}. 
Since $p$ is proper and generically of degree 1, we have $p_*\big[\mathcal{M}''\big]=\big[\mathcal{M}'\big]$.
The second statement then follows from the push-pull formula. \qed

\begin{lemma}[dimension count]\label{dim}
    We have $\dim \mathcal{M}'=\dim \mathcal{M}''=19$ and $\dim \mathcal{M}_\omega=18$. Moreover, the moduli spaces $\mathcal{M}_E,\mathcal{M}''$ and $\mathcal{M}'$ are all irreducible.
\end{lemma}

\textit{Proof}. Recall that $\mathcal{M}_E^{\mathrm{sm}}$ is the open stack parametrizing tuples $(E,p_1, \dots, p_{10},L)$ where $E$ is a smooth elliptic curve.
In the proof of Lemma 6.3 in \cite{Liu1}, the author showed that $\mathcal{M}_E^{\mathrm{sm}}$ is an open substack of the universal curve over $\mathcal{M}_{1,9}$. In particular, $\mathcal{M}_E^{\mathrm{sm}}$ is irreducible. Furthermore, the open substack $\mathcal{M}_E^{\mathrm{sm}}$ is dense in $\mathcal{M}_E$.
Indeed, the coordinate descriptions in the proof of Lemma 6.4 in \cite{Liu1} show that every nonsmooth stratum has dimension at most 9. Hence $\dim (\mathcal{M}_E \setminus \mathcal{M}_E^{\mathrm{sm}}) \leq 9$. Thus $\mathcal{M}_E \setminus \mathcal{M}_E^{\mathrm{sm}}$ cannot contain an irreducible component of $\mathcal{M}_E$.
Therefore, we assert $\mathcal{M}_E$ is irreducible.
Thus we have $$\dim {\mathcal{M}_E}= \dim \mathcal{M}_E^{\mathrm{sm}}=\dim \mathcal{M}_{1,9}+1=10.$$

Since $\mathcal{M}''$ is an open set of a Grassmann bundle $G(3,\mathcal{V})$ over $\mathcal{M}_E$, it is irreducible. Furthermore, we have $$\dim \mathcal{M}''=\dim G(3,6)+\dim \mathcal{M}_E=9+10=19.$$
By Lemma \ref{lemma4.9}, we have $\dim \mathcal{M}'=\dim \mathcal{M}''=19$. Since $p$ is surjective and $\mathcal{M}''$ is irreducible, the moduli space $\mathcal{M}'$ is irreducible.
For the last statement, it suffices to prove that $\mathcal{M}_{\omega,\{9,10\}}$ has codimension 4. 
Recall that this is the locus in $\mathcal{M}_{5,10} \setminus \mathcal{M}_{5,10}^3$ where the first eight marked points lie on a hyperplane.
Therefore, the fiber of the forgetful map $$\mathcal{M}_{\omega,\{9,10\}} \rightarrow \mathcal{M}_{5,2} \setminus \mathcal{M}_{5,2}^3 $$ corresponds to a general element in the complete canonical linear series.
Therefore, the dimension of $\mathcal{M}_{\omega,\{9,10\}}$ is $14+4=18$. \qed

\begin{prop}\label{prop4.11}
    The fundamental class $[\mathcal{M}']$ is tautological.
\end{prop}
\textit{Proof}. Let $D$ be the degeneracy locus of the evaluation map $$e:f_*\omega_f^{\otimes 2} \longrightarrow \displaystyle\bigoplus_{i=1}^{10} \sigma_i^*\omega_f^{\otimes 2},$$ endowed with the determinantal substack structure defined by its maximal minors.
The source and target have ranks 12 and 10 respectively, so every irreducible component of $D$ has codimension at most 3.

By Lemma \ref{dim}, the closure of $\mathcal{M}'$ has codimension 3, whereas $\mathcal{M}_\omega$ has codimension 4.
Thus no irreducible component of $D$ is contained in $\mathcal{M}_\omega$.
Since $D=\mathcal{M}' \cup \mathcal{M}_\omega$ set-theoretically, it follows that $$D_\mathrm{red}=\overline{\mathcal{M}'},$$ where $D_\mathrm{red}$ is the reduced substack of $D$.
Consequently, $\big[D\big]=k\big[\mathcal{M}'\big]$ for some positive integer $k$.
Since $D$ has the expected codimension 3, we can use Porteous' formula to compute its fundamental class $\big[D\big]$.
Using the same notation as Theorem 12.4 in \cite{3264}, we have 
\begin{equation}
    \big[D\big]=\Delta_1^3\left[\frac{c\left(\displaystyle\bigoplus_{i=1}^{10} \sigma_i^*\omega_f^{\otimes 2}\right)}{c\left(f_*\omega_f^{\otimes 2}\right)}\right]=\Delta_1^3\left[\frac{\displaystyle\prod_{i=1}^{10}c\left(\sigma_i^*\omega_f^{\otimes 2}\right)}{c\left(f_*\omega_f^{\otimes 2}\right)}\right].
\end{equation}

By definition for each $1 \leq i \leq 10$, we have $c_1\big(\sigma_i^*\omega_f^{\otimes 2}\big)=c_1\big((\sigma_i^*\omega_f)^{\otimes 2}\big)=2\psi_i$ and $c_j\big(\sigma_i^*\omega_f^{\otimes 2}\big)=0$ for $j \geq 2$.
By Grothendieck-Riemann-Roch, all the Chern classes of $f_*\omega_f^{\otimes 2}$ can be expressed in $\kappa$ classes. 
Therefore, the fundamental class $\big[D\big]$ is the determinant of a 3 by 3 matrix, with each entry tautological. 
In particular, the fundamental class $\big[D\big]$ is tautological. Hence $[\mathcal{M}']$ is tautological. \qed

\textit{Proof of Theorem \ref{theorem}}.
We have the exact sequences 
$$A_*(\mathcal{M}_{5,10}^3) \rightarrow A_*(\mathcal{M}_{5,10}) \rightarrow A_*(\mathcal{M}_{5,10} \setminus \mathcal{M}_{5,10}^3) \rightarrow 0,$$
$$A_*(\mathcal{M}_\omega) \rightarrow A_*(\mathcal{M}_{5,10} \setminus \mathcal{M}_{5,10}^3) \rightarrow A_*((\mathcal{M}_{5,10} \setminus \mathcal{M}_{5,10}^3)\setminus\mathcal{M}_\omega) \rightarrow 0,$$
$$A_*( \mathcal{M}') \rightarrow A_*((\mathcal{M}_{5,10} \setminus \mathcal{M}_{5,10}^3)\setminus \mathcal{M}_\omega) \rightarrow A_*(U_{10}) \rightarrow 0.$$

In the paper by Samir Canning and Hannah Larson \cite{HS}, they prove that all classes supported on $\mathcal{M}_{5,10}^3$ are tautological. Thus it suffices to prove $A^*(\mathcal{M}_{5,10} \setminus \mathcal{M}_{5,10}^3)$ is tautological.

Let $r$ be the map $\mathcal{M}' \rightarrow (\mathcal{M}_{5,10} \setminus \mathcal{M}_{5,10}^3)\setminus \mathcal{M}_\omega$.
By Corollary 2.9 in \cite{Liu} and Corollary \ref{coro2.3}, it suffices to prove that the image of $r_*:A_*( \mathcal{M}') \rightarrow A_*((\mathcal{M}_{5,10} \setminus \mathcal{M}_{5,10}^3)\setminus \mathcal{M}_\omega)$ is tautological. Take $\beta$ to be any class in $A_*(\mathcal{M}')$.
By Corollary \ref{coro4.8}, there exists a tautological class $\gamma$ on the ambient smooth stack such that 
$\beta=r^*\gamma \cdot [\mathcal{M}']$. By the push-pull formula, we have $$r_*(\beta)=r_*(r^*\gamma \cdot [\mathcal{M}'])=\gamma \cdot [\mathcal{M}'].$$
That $r_*(\beta)$ is tautological follows from Proposition \ref{prop4.11}. \qed

\newpage

\appendix
\counterwithin{table}{section}
\section{Configurations of auxiliary curves}

For the reader's convenience, we reproduce the 15 configurations of degree 5 auxiliary curves of genus 1 appearing in Theorem 1.2 of \cite{Liu1}. For the diagram conventions and a detailed description of each configuration, see Appendices B and D of \cite{Liu1}.

\newlength{\ecColumnWidth}
\newlength{\ecDiagramWidth}

\tikzset{
  ec component/.style={
    circle,
    draw,
    minimum size=5.5mm,
    inner sep=0pt,
    font=\small
  },
  ec singularity/.style={
    rectangle,
    draw,
    minimum size=5.5mm,
    inner sep=0pt,
    font=\small
  },
  ec degree/.style={
    font=\scriptsize,
    inner sep=1pt
  }
}

\newenvironment{ecdiagram}{%
  \begin{tikzpicture}[
    x=1cm,
    y=.85cm,
    line width=.45pt,
    every label/.style={ec degree}
  ]
  \path[use as bounding box]
    (-1.7,-1.45) rectangle (1.7,1.45);
}{%
  \end{tikzpicture}%
}

\newcommand{\ecSmooth}{%
  \begin{ecdiagram}
    \node[
      ec component,
      label=below:{$\deg 5$}
    ] at (0,0) {$1$};
  \end{ecdiagram}%
}

\newcommand{\ecNodal}{%
  \begin{ecdiagram}
    \node[
      ec component,
      label=below:{$\deg 5$}
    ] (a) at (0,-.45) {$0$};

    \draw (a.65)
      .. controls (.48,1.15) and (-.48,1.15)
      .. (a.115);
  \end{ecdiagram}%
}

\newcommand{\ecTwoCycle}[2]{%
  \begin{ecdiagram}
    \node[
      ec component,
      label=above:{$\deg #1$}
    ] (a) at (0,.55) {$0$};

    \node[
      ec component,
      label=below:{$\deg #2$}
    ] (b) at (0,-.55) {$0$};

    \draw (a) to[bend left=38] (b);
    \draw (a) to[bend right=38] (b);
  \end{ecdiagram}%
}

\newcommand{\ecTriangle}[3]{%
  \begin{ecdiagram}
    \node[
      ec component,
      label=above:{$\deg #1$}
    ] (a) at (0,.65) {$0$};

    \node[
      ec component,
      label=below:{$\deg #2$}
    ] (b) at (-.75,-.55) {$0$};

    \node[
      ec component,
      label=below:{$\deg #3$}
    ] (c) at (.75,-.55) {$0$};

    \draw (a)--(b)--(c)--(a);
  \end{ecdiagram}%
}

\newcommand{\ecFourCycle}{%
  \begin{ecdiagram}
    \node[
      ec component,
      label=above:{$\deg 1$}
    ] (a) at (-.65,.55) {$0$};

    \node[
      ec component,
      label=above:{$\deg 1$}
    ] (b) at (.65,.55) {$0$};

    \node[
      ec component,
      label=below:{$\deg 1$}
    ] (c) at (.65,-.55) {$0$};

    \node[
      ec component,
      label=below:{$\deg 2$}
    ] (d) at (-.65,-.55) {$0$};

    \draw (a)--(b)--(c)--(d)--(a);
  \end{ecdiagram}%
}

\newcommand{\ecFiveCycle}{%
  \begin{ecdiagram}
    \node[
      ec component,
      label=above:{$\deg 1$}
    ] (a) at (0,.8) {$0$};

    \node[
      ec component,
      label=left:{$\deg 1$}
    ] (b) at (-.8,.2) {$0$};

    \node[
      ec component,
      label=below:{$\deg 1$}
    ] (c) at (-.5,-.75) {$0$};

    \node[
      ec component,
      label=below:{$\deg 1$}
    ] (d) at (.5,-.75) {$0$};

    \node[
      ec component,
      label=right:{$\deg 1$}
    ] (e) at (.8,.2) {$0$};

    \draw (a)--(b)--(c)--(d)--(e)--(a);
  \end{ecdiagram}%
}

\newcommand{\ecElliptic}[3][0mm]{%
  \begin{ecdiagram}
    \begin{scope}[overlay,xshift=1.8mm,yshift=#1]
      \node[
        ec singularity,
        label=#2:{$\deg 0$}
      ] (s) at (0,0) {$1$};

      \foreach \xx/\yy/\dd/\pos [count=\i] in {#3} {
        \node[
          ec component,
          label=\pos:{$\deg \dd$}
        ] (b\i) at (\xx,\yy) {$0$};

        \draw (s)--(b\i);
      }
    \end{scope}
  \end{ecdiagram}%
}

\newcommand{\ecCell}[2]{%
  \begin{minipage}[c]{\ecDiagramWidth}
    \centering
    \resizebox{\linewidth}{!}{#2}\par
    \smallskip
    {\small (#1)\par}
  \end{minipage}%
}

\begingroup

\setlength{\LTpre}{6pt}
\setlength{\LTpost}{6pt}
\setlength{\tabcolsep}{4pt}

\setlength{\ecDiagramWidth}{.24\textwidth}

\setlength{\ecColumnWidth}{.94\textwidth}
\addtolength{\ecColumnWidth}{-4\tabcolsep}
\divide\ecColumnWidth by 3

\begin{longtable}{@{}*{3}{>{\centering\arraybackslash}m{\ecColumnWidth}}@{}}

\caption{The fifteen degree-five genus-one configurations.}
\label{tab:configurations}\\
\toprule
\endfirsthead

\multicolumn{3}{c}{%
  \small Table~\thetable\ (continued)
}\\
\toprule
\endhead

\midrule
\multicolumn{3}{r}{%
  \small Continued on the next page
}\\
\endfoot

\endlastfoot

\ecCell{1}{\ecSmooth}
&
\ecCell{2}{\ecNodal}
&
\ecCell{3}{\ecTwoCycle{1}{4}}
\\[2mm]
\midrule

\ecCell{4}{\ecTwoCycle{2}{3}}
&
\ecCell{5}{\ecTriangle{1}{2}{2}}
&
\ecCell{6}{\ecTriangle{1}{1}{3}}
\\[2mm]
\midrule

\ecCell{7}{\ecFourCycle}
&
\ecCell{8}{\ecFiveCycle}
&
\ecCell{9}{%
  \ecElliptic[0mm]{above}{%
    0/-.85/5/below%
  }%
}
\\[2mm]
\midrule

\ecCell{10}{%
  \ecElliptic{left}{%
    0/.85/1/above,
    0/-.85/4/below%
  }%
}
&
\ecCell{11}{%
  \ecElliptic{left}{%
    0/.85/2/above,
    0/-.85/3/below%
  }%
}
&
\ecCell{12}{%
  \ecElliptic[-2mm]{below}{%
    -1/0/1/below,
    0/.85/1/above,
    1/0/3/below%
  }%
}
\\[2mm]
\midrule

\ecCell{13}{%
  \ecElliptic[-2mm]{below}{%
    -1/0/1/below,
    0/.85/2/above,
    1/0/2/below%
  }%
}
&
\ecCell{14}{%
  \ecElliptic[-2mm]{below}{%
    -1/-.15/1/below,
    -.6/.8/1/above,
    .6/.8/1/above,
    1/-.15/2/below%
  }%
}
&
\ecCell{15}{%
  \ecElliptic{above}{%
    -1/0/1/below,
    -.7/.8/1/above,
    .7/.8/1/above,
    1/0/1/below,
    0/-.85/1/below%
  }%
}
\\[2mm]
\bottomrule
\end{longtable}
\endgroup

\section{Magma computations}\label{AB}
This section contains the Magma code used for the computations in this paper.

\subsection{Computation of the determinant of the $9 \times 9$ matrix in the proof of Proposition \ref{prop3.1}}\label{B1}

\begin{verbatim}
Z := Integers();

A := Matrix(Z, 9, 9, [
     0,-2,-2,-2,2,2,2,2,2,
    -2, 0,-2,-2,2,2,2,2,2,
    -2,-2, 0,-2,2,2,2,2,2,
    -2,-2,-2, 0,2,2,2,2,2,
    -2,-2,-2,-2,4,2,2,2,2,
    -2,-2,-2,-2,2,4,2,2,2,
    -2,-2,-2,-2,2,2,4,2,2,
    -2,-2,-2,-2,2,2,2,4,2,
    -2,-2,-2,-2,2,2,2,2,4
]);

print Determinant(A);
\end{verbatim}
\subsection{Computation of the relations among the classes $T_{ij}$ and $E$}\label{B2}

\begin{verbatim}

Q := Rationals();

S := [5..10];
Pairs := [{i,j} : i,j in S | i lt j];

Rows := [
    [Q | (#(mn meet ij) eq 1) select 1 else 0
         : ij in Pairs]
        cat [Q | -1]
    : mn in Pairs
];

Rank(Matrix(Q, Rows));

\end{verbatim}
\subsection{Computation of the coefficients of $G(u,v)$}\label{B3}

\begin{verbatim}
QQ := Rationals();
R<A,B,C,D,E> := PolynomialRing(QQ, 5);
T<u,v> := PolynomialRing(R, 2);

M1 := Matrix(T, 4, 4, [
     0,  1, -1,   B,
     1,  0,  0,   0,
    -1,  0,  0,   C,
     B,  0,  C, 2*A
]);

M2 := Matrix(T, 4, 4, [
    0,  1,  0,   0,
    1,  0, -1,   0,
    0, -1,  0,   E,
    0,  0,  E, 2*D
]);

G := Determinant(u*M1 + v*M2);
print "G(u,v) =", G;


a := [
    (QQ!1 / Binomial(4,k)) *
    MonomialCoefficient(G, u^k*v^(4-k))
    : k in [0..4]
];

a0 := a[1];
a1 := a[2];
a2 := a[3];
a3 := a[4];
a4 := a[5];

for k in [0..4] do
    printf "a%o = %o\n", k, a[k+1];
end for;
\end{verbatim}

\subsection{Verification of reducedness and codimension of the cusp locus}\label{B4}
\begin{verbatim}
K := Rationals();
R<A,B,C,D,E> := PolynomialRing(K,5);

s := B+C+E;

a0 := E^2;
a4 := C^2;
a1 := E*s/2+D;
a2 := (s^2+2*C*E+4*A+4*D)/6;
a3 := C*s/2+A;

G1 := a0*a4-4*a1*a3+3*a2^2;
G2 := Determinant(Matrix(R,3,3,[
    a4,a3,a2,
    a3,a2,a1,
    a2,a1,a0
]));

I := ideal<R | G1,G2>;

d := Dimension(I);
reduced := IsRadical(I);

print "Dimension:", d;
print "Reduced:", reduced;

assert d eq 3;
assert reduced;
\end{verbatim}

\subsection{Verification of reducedness and codimension of the nodal locus}\label{B5}

\begin{verbatim}
K := Rationals();
R<A,B,C,D,E> := PolynomialRing(K,5);

s := B+C+E;
a0 := E^2;
a4 := C^2;
a1 := E*s/2+D;
a2 := (s^2+2*C*E+4*A+4*D)/6;
a3 := C*s/2+A;

G1 := a0*a4-4*a1*a3+3*a2^2;
G2 := Determinant(Matrix(R,3,3,[
    a4,a3,a2,
    a3,a2,a1,
    a2,a1,a0
]));

Delta := G1^3-27*G2^2;
I := ideal<R | Delta>;

d := Dimension(I);
reduced := IsRadical(I);

print "Dimension:", d;
print "Reduced:", reduced;

assert d eq 4;
assert reduced;   
\end{verbatim}

\subsection{Computation of the relations from \eqref{eqM4}}\label{B6}

\begin{verbatim}
QQ := Rationals();
Labels := [1..10];

Quadruples := [
    [i,j,k,l] : i,j,k,l in Labels |
    i lt j and j lt k and k lt l
];

Columns := [{i,j} : i,j in Labels | i lt j]
    cat [Seqset(s) : s in Quadruples];

Rows := [];

for s in Quadruples do
    S := Seqset(s);
    Splits := [{i} : i in s]
        cat [{s[1],s[j]} : j in [2..4]];

    for H in Splits do
        m := (#H eq 1) select 6 else 12;
        Append(~Rows, [
            QQ |
            ((I meet S) eq H or (I meet S) eq (S diff H))
                select m else 0
            : I in Columns
        ] cat [QQ | -1]);
    end for;
end for;

Rank(Matrix(QQ, Rows));
\end{verbatim}

\end{document}